\documentclass[reqno]{amsart}
\usepackage[T1]{fontenc}
\usepackage[leqno]{amsmath} 
\usepackage{amssymb, amsthm, multicol, graphicx, thmtools}
\usepackage[hypertexnames=false]{hyperref}
\usepackage{parskip}
\usepackage{fancyhdr}
\usepackage[margin = 1 in]{geometry}
\usepackage{array}
\usepackage{tikz}
\usepackage{tikz-cd}
\usepackage{mathrsfs}
\usepackage{enumitem}
\usepackage{mathtools}
\usepackage{xspace}
\usepackage{graphicx}
\usepackage{chngcntr}
\usepackage{colonequals}
\usepackage{stmaryrd}
\usepackage{tcolorbox}
\usepackage{nameref}

\hypersetup{
	colorlinks = true,
	linkcolor = {blue}
}

\let\oldthebibliography\thebibliography
\let\endoldthebibliography\endthebibliography
\renewenvironment{thebibliography}[1]{%
	\oldthebibliography{ABCD999}
}{%
	\endoldthebibliography
}

\makeatletter
\newcommand{\leqnomode}{\tagsleft@true}
\newcommand{\reqnomode}{\tagsleft@false}
\makeatother

\makeatletter
\@ifundefined{newcounteralias}{}{%
	\renewcommand\thmt@autorefsetup{\@xa\def\csname\thmt@envname autorefname\@xa\endcsname\@xa{\thmt@thmname}}%
}
\makeatother

\newtheorem{theorem}{Theorem}[section]
\newtheorem{lemma}[theorem]{Lemma}

\newtheorem{prop}[theorem]{Proposition}

\theoremstyle{definition}
\newtheorem{defn}[theorem]{Definition}

\theoremstyle{remark}
\newtheorem{remark}[theorem]{Remark}

\newcommand{\Z}{\mathbb{Z}}

\newcommand{\Fp}[1][p]{\mathbb{F}_{#1}}
\newcommand{\dott}[2]{#1 _1, \dots , #1 _{#2}}

\newcommand{\mmial}[3]{#1_1^{#2_1} \dots #1_{#3}^{#2_{#3}}}

\newcommand{\PP}[2]{\mathbb{P}^{#1}_{#2}}

\newcommand{\pe}{\mathfrak{p}}
\newcommand{\qu}{\mathfrak{q}}
\newcommand{\emm}{\mathfrak{m}}

\DeclareMathOperator{\id}{id}

\DeclareMathOperator{\coker}{coker}

\DeclareMathOperator{\spec}{Spec}

\DeclareMathOperator{\supp}{Supp}

\DeclareMathOperator{\rank}{rank}

\renewcommand{\hom}{\text{Hom}}

\DeclareMathOperator{\pgl}{PGL}

\DeclareMathOperator{\psl}{PSL}

\newcommand{\oak}[2]{\Omega_{#1/#2}}
\newcommand{\wx}[1]{\omega_{#1}}

\newcommand{\wxdot}[1]{\omega _{#1}^{\bullet}}

\newcommand{\him}{H^i_{\emm}}
\newcommand{\hdm}[1][d]{H^{#1} _{\emm}}

\newcommand{\mpe}{\emm^{[p^e]}}

\newcommand{\hrfewrwr}[2]{\hom _{#1} \left( F^{#2}_* \omega_{#1}, \omega_{#1} \right)}

\newcommand{\xhat}[1]{\widehat{#1}}

\title{Counterexamples to Antinilpotence}
\author{Gari Chua}
\date{}
\address{Department of Mathematics, University of Utah, 155 S 1400 E, Salt Lake City, UT 84112, United States of America}
\email{gari.chua@utah.edu}
\date{}

\begin{document}	
	\begin{abstract}
		We show that for every prime $p > $ 0 and positive integer $d \ge $ 3, there exists a Noetherian $F$-finite local domain $R$ of dimension $d$ and a prime ideal $\pe$ of $R$ such that $R$ is $F$-antinilpotent but $R_{\pe}$ is not $F$-antinilpotent. This will imply that for every prime $p > $ 0 and positive integer $d' \ge $ 2, there exists a Noetherian $F$-finite local domain $R'$ of dimension $d'$ such that $R'$ is Cartier antinilpotent but not $F$-antinilpotent. Finally, we find a finite Cartier antinilpotent Cartier module $M$ of $R'$ such that its completion $\xhat{M}$ is not Cartier antinilpotent. 
	\end{abstract}
	
	\maketitle

	\section{Introduction}
	
	Unless specified otherwise, by a ring, we mean a commutative Noetherian $F$-finite ring with unity of characteristic $p > 0$. For any nonnegative integer $e$, we have the Frobenius map $F^e_R: R \to F^e_* R$ given by $r \mapsto F^e_* (r^{p^e})$. The subscript $R$ will be dropped if the ring is understood.
	
	The Frobenius map on $R$ induces a natural Frobenius action $F$ on the local cohomology modules $\him (R)$ for $0 \le i \le \dim R$. The use of the Frobenius action on local cohomology to study singularities of schemes has been of interest since the late 60s and 70s, with the foundational results of \cite{Kun69} and \cite{PS73}. Some more work in this direction can be found in \cite{HR76}, \cite{HS77}, and \cite{Fed83}, where the notion of $F$-injectivity is coined. Recall that a ring $R$ is $F$-injective if the Frobenius action on all $\him (R)$ is injective for all maximal ideals $\emm$ of $R$. Smith, building off previous work of Hartshorne-Speiser and Hochster-Huneke (cf. \cite{HH90}), generalized the notion of Frobenius action on local cohomology in \cite{Smi97} with the theory of $R[F]$-modules (Definition \ref{def:rfmodule}). That paper proved that if $R$ is Cohen-Macaulay, then $R$ is $F$-rational (a characteristic $p$ analogue of rational singularities) if and only if $\hdm[\dim R] (R)$ is a simple $R[F]$-module; i.e., the only submodules $N$ of $\hdm[\dim R] (R)$ such that $F (N) \subseteq N$ (defined as $F$-stable submodules in \cite{EH08}) are the trivial ones.
	
	The notion of $F$-antinilpotence (Definition \ref{def:antinilpotence} (1)) was first introduced in \cite{EH08} to understand $FH$-finite rings, which are rings that have only finitely many $F$-stable submodules for each local cohomology module (a weakening of the $F$-rationality condition in \cite{Smi97}). In that paper, they observed that $F$-antinilpotent rings are $F$-injective. The theory of $F$-antinilpotent rings was further explored in \cite{Ma14} (which proved that $F$-pure rings are $F$-antinilpotent) and \cite{MQ18}. Thus, $F$-antinilpotence is a singularity notion in between $F$-purity and $F$-injectivity.
	
	Matlis duality then transports questions about local cohomology to questions about the cohomologies of the dualizing complex $\wxdot{R}$. Dual to the $F$-stable submodules of $\him (R)$ are the Cartier submodules of $\mathcal{H}^{-i} (\wxdot{R})$ (if they exist), introduced in \cite{BB11} (though it has also appeared earlier, say in \cite{Gab04}). The theory of Cartier modules is a generalization of the notion of submodules compatible with $T^e_R: F^e_* \wx{R} \to \wx{R}$, which has appeared in different versions in \cite{HS77} and \cite{MR85} among others (see also \cite{Sch11}, \cite{BS13}). Schwede also proposed the notion of Cartier antinilpotence (Definition \ref{def:antinilpotence} (2) cf. \cite{dSMV26}, \cite{SS26}) as a dual companion to $F$-antinilpotence. Cartier antinilpotence is a weaker notion than $F$-antinilpotence in general, but by Matlis duality, if $R$ is complete, the two notions of antinilpotence are equivalent. Cartier antinilpotence is also easily seen to satisfy the property that if a local ring is Cartier antinilpotent, then so are further localizations (cf. \cite[Chapter 2, Lemma 5.23]{SS26}). 
	
	\cite[Chapter 2, Question 5.32]{SS26} gives three open problems regarding $F$-antinilpotence and Cartier antinilpotence for Noetherian local rings $(R, \emm)$. For completeness, we list them down here:
	\begin{enumerate}
		\item Assuming $R$ is equidimensional: if $R$ is Cartier antinilpotent, is $R$ also $F$-antinilpotent?
		
		\item Assuming $R$ is equidimensional: If $(M, \phi)$ is an antinilpotent finite Cartier module over $R$, is the completion $\xhat{M}$ Cartier antinilpotent as well?
		
		\item If $R$ is $F$-anti-nilpotent, are its localizations also? Is the $F$-antinilpotent locus open?
	\end{enumerate}
	
	Question (1) also appears in \cite[Question 2.8]{dSMV26}. In the same paper, there is partial progress towards Question (3). More precisely, \cite[Theorem 2.10]{dSMV26} asserts that for an $\mathbb{N}$-graded ring $R$ over an $F$-finite field with homogeneous maximal ideal $\emm$, $R$ is Cartier antinilpotent if and only if  $R_{\emm}$ is Cartier antinilpotent if and only if $R_{\emm}$ is $F$-antinilpotent. However, this result does not imply Question (3) is true in the $\mathbb{N}$-graded over an $F$-finite field case, as the graded assumption is lost after localization (cf. \cite[Remark 2.11]{dSMV26}). 
	
	This article answers Questions (1)-(3) in the negative.
	
	\begin{theorem}
		\label{thm:notlocalize}
		For each prime $p > 0$ and each positive integer $d \ge 3$, there exists a Noetherian $F$-finite Cohen-Macaulay local domain $R$ of dimension $d$ and a prime ideal $\pe$ of $R$ such that $R$ is $F$-antinilpotent but $R_{\pe}$ is not $F$-antinilpotent.
	\end{theorem}
	
	The localization $R_{\pe}$ in the proof of Theorem \ref{thm:notlocalize} then immediately gives us an example of a non-$F$-antinilpotent but Cartier antinilpotent ring.
	
	\begin{theorem}
		\label{thm:fannotcan}
		For each prime $p > 0$ and each positive integer $d' \ge 2$, there exists a (necessarily non-complete) Noetherian $F$-finite Cohen-Macaulay local domain $R'$ of dimension $d'$ such that $R'$ is Cartier anti-nilpotent but not $F$-antinilpotent.
	\end{theorem}
	
	The canonical module of $R_{\pe}$ gives us a counterexample against (2).
	
	\begin{theorem}
		\label{thm:compnotantinil}
		In the setting of \ref{thm:fannotcan}, there exists an antinilpotent finite Cartier module $(M, \phi)$ over $R'$ whose completion $\xhat{M}$ is not Cartier antinilpotent.
	\end{theorem}
	
	We wish to remark that Theorem \ref{thm:notlocalize} does not contradict the result of \cite[Theorem 2.10]{dSMV26}. Indeed, our $R$ in Section 3 is already local and $\emm$-adically complete, and $R = R_{\emm}$ is $F$-antinilpotent by Theorem \ref{thm:cartierantinilpotence}.
	
	\subsection*{Acknowledgements}
	The author thanks Karl Schwede for suggesting this problem and for comments on a previous draft, as well as for teaching him a lot of the theory of $F$-singularities from the perspective of canonical modules and local cohomology. He also thanks Rahul Ajit, Anne Fayolle, and Suchitra Pande for enlightening conversations.
	
	\subsection*{AI Statement} The original example, which was only in characteristic 2 and dimension 3, was found by Claude's Opus 5.5 using a Claude account provided to Karl Schwede, although a few other experts have previously known a different counterexample proposed by ChatGPT 5.6 Sol. The human author then generalized the example to all characteristics and all bigger dimensions. Most, but not all, steps in the proof followed the strategies that Opus 5.5 initially proposed, with the human author generalizing the proofs to all characteristics and all bigger dimensions. The proof has also been substantially restructured to reflect the author's understanding and tastes. 
	
	OpenAI's ChatGPT 6.3 Astra was used to do the following:
	\begin{enumerate}
		\item Compute the Galois group in Proposition \ref{prop:galoisgroup}
		
		\item Suggest that Theorem \ref{thm:compnotantinil} follows from the example in Theorem \ref{thm:fannotcan}
		
		\item Look for references and check every citation against its source
		
		\item Proofread the article for accuracy.
	\end{enumerate}
	
	All writing in this article was done by the human author, who takes full responsibility for the contents of this article.
	
	\section{Preliminaries}
	
	\subsection{Dualizing Complexes, Canonical Modules, and Local Cohomology}
	
	The notions of $F$-anti-nilpotent and Cartier anti-nilpotent singularities are defined using dualizing complexes and local cohomology. We briefly sketch their theory. Some standard references for this are \cite{BH98}, \cite{ILL07}, \cite{stacks-project}.
	
	For simplicity, in this subsection we assume in addition that $R$ is a local ring with maximal ideal $\emm$ and residue field $k$. For an $R$-module $M$, denote by $\xhat{M}$ the completion of $M$ with respect to $\emm$.
	
	\subsubsection{Local Cohomology, Dualizing Complexes, and Canonical Modules}
	
	We record definitions and basic properties of local cohomology in this subsection.
	
	\begin{defn}
		Let $I \subseteq R$ be an ideal, and $M$ be an $R$-module. Define
		\[ \Gamma _I (M) := \{ m \in M: I^t m = 0 \text{ for some nonnegative integer } t \}. \]
		
		The functor $\Gamma _I (-)$ is a left-exact functor. We define the $i$th local cohomology functor with respect to $I$, denoted by $H^i_I (-)$, to be the $i$th right derived functor of $\Gamma _ I (-)$.
	\end{defn}
	
	\begin{remark}
		By exactness of Frobenius, we have canonical isomorphisms $H^i_I (F^e_* R) \cong F^e_* H^i_I (R)$ for all $i, e \ge 0$.
	\end{remark}
	
	\begin{defn}
		A dualizing complex for $R$ is a complex $C^{\bullet}$ of $R$-modules such that the following hold:
		\begin{enumerate}
			\item $C^{\bullet}$ has finite injective dimension, all but finitely many cohomologies of $C^{\bullet}$ are zero, and the nonzero cohomologies are all finitely-generated $R$-modules; and
			
			\item The natural map $R \to \textbf{R} \hom _R (C^{\bullet}, C^{\bullet})$ is a quasi-isomorphism; i.e., it induces an isomorphism of all respective cohomologies.
		\end{enumerate}
		
		We denote a dualizing complex of $R$ by $\wxdot{R}$. If $R$ is locally equidimensional (i.e., $\dim R_{\pe}$ is constant as $\pe$ runs through all minimal primes of $R$) and admits a dualizing complex $\wxdot{R}$, then we define a canonical module $\wx{R}$ of $R$ to be the lowest nonzero cohomology of $\wxdot{R}$.
	\end{defn}
	
	\begin{remark}
		Dualizing complexes may not exist. In our setting, where our rings are Noetherian and $F$-finite, dualizing complexes exist by \cite[Remark 13.6]{Gab04} or more generally by \cite[Theorem 1.0.1]{BBST26}. Furthermore, dualizing complexes, if they exist, are not unique. For example, if $\wxdot{R}$ is a dualizing complex for $R$, then so is $\wxdot{R} [n]$ for any $n \in \Z$. However, if $R$ is locally equidimensional and admits a dualizing complex, then we can pick a normalized dualizing complex $\wxdot{R}$; i.e., a dualizing complex such that $\mathcal{H}^{i} (\wxdot{R}) = 0$ for all $i < - \dim R$ and $\mathcal{H}^{-\dim R} (\wxdot{R}) \neq 0$. This dualizing complex is unique up to quasi-isomorphism. In this case, we have that the canonical module of $R$ is $\wx{R} = \mathcal{H}^{- \dim R} (\wxdot{R})$. Henceforth, whenever $R$ is locally equidimensional, we will only consider normalized dualizing complexes.
	\end{remark}
	
	We now also assume $R$ is locally equidimensional, so that normalized dualizing complexes are unique up to quasi-isomorphism.
	
	\begin{defn}
		\label{def:trace}
		The derived Grothendieck duality functor is defined to be $\textbf{R} \hom _R (-, \wxdot{R})$. Similarly we define the non-derived Grothendieck duality functor to be $\hom _R (-, \wx{R})$. Applying this functor to the Frobenius map $F^e_R$ gives us the Frobenius trace map
		\[ T^e_R: F^e_* \wx{R} \cong \wx{F^e_* R} = \hom _R (F^e_* R, \wx{R}) \to \hom _R (R, \wx{R}) \cong \wx{R}. \]
	\end{defn}
	
	\begin{remark}
		\label{rem:tracegenerates}
		If $R$ is also $S_2$, then the Frobenius trace freely generates the $F^e_* R$-module $\hom _R (F^e_* \wx{R}, \wx{R})$. There is an explicit isomorphism
		\[ F^e_* R \to \hom _R (F^e_* \wx{R}, \wx{R}), \hspace{10 pt} F^e_* r \mapsto T^e_R \circ F^e_* r. \]
		
		Furthermore, for any prime ideal $\pe \in \spec R$, the localized Frobenius trace $(T^e_R)_{\pe}$ also freely generates $\hrfewrwr{R_{\pe}}{e}$; i.e., $T^e_{R_{\pe}}$ and $(T^e_R)_{\pe}$ agree up to multiplication by a unit in $R_{\pe}$.
	\end{remark}
	
	We now relate local cohomology with dualizing complexes through local duality.
	
	\begin{prop}[Local Duality, cf. {\cite[\href{https://stacks.math.columbia.edu/tag/0AAK}{Tag 0AAK}]{stacks-project}}]
		\label{prop:localduality}
		For every nonnegative integer $i$, we have
		\[ \hom_R (\mathcal{H}^{-i} (\wxdot{R}), E) \cong \him (R), \hspace{10 pt} \mathcal{H}^{-i} (\wxdot{R})^{\wedge} \cong \hom _R (\him (R), E), \]
		
		where $\wedge$ denotes $\emm$-adic completion, and $E$ is an injective hull of $R/\emm$ as an $R$-module. In particular, if $d = \dim R$, then  
		\[ \hom _R (\wx{R}, E) \cong \hdm (R), \hspace{10 pt} \hom _R (\hdm (R), E) \cong \wx{\xhat{R}}. \]
	\end{prop}
	
	\subsection{Cartier Modules and Modules with Frobenius Actions}
	
	The theory of Cartier modules was introduced by Blickle and Böckle in \cite{BB11}, as a generalization of some constructions in positive characteristic commutative algebra. We briefly recall some definitions and results.
	
	\begin{defn}
		Let $R$ be a ring, $M, N$ be $R$-modules, and $e$ be a nonnegative integer. 
		
		\begin{enumerate}[leftmargin = *, label = (\arabic*)]
			\item A $p^e$-linear map from $M$ to $N$ is a additive map $\phi: M \to N$ such that for any $r \in R$ and $x \in M$, we have $\phi (rx) = r^{p^e} \phi (x)$. In other words, it is an $R$-linear map $\phi: M \to F^e_* N$.
			
			\item A $p^{-e}$-linear map from $M$ to $N$ is an additive map $\phi: M \to N$ such that for any $r \in R$ and $x \in M$, we have $r\phi (x) = \phi (r^{p^e} x)$. In other words, it is an $R$-linear map $\phi: F^e_* M \to N$.
		\end{enumerate}
	\end{defn}
	
	\begin{remark}
		If $e$ and $d$ are nonnegative integers, then the composition of a $p^e$-linear map (resp. $p^{-e}$-linear map) with a $p^d$-linear map (resp. $p^{-d}$-linear map) is $p^{e + d}$-linear (resp. $p^{-e-d}$-linear). In particular, composing a $p^e$-linear map (resp. $p^{-e}$-linear map) with itself $d$ times produces a $p^{ed}$-linear map (resp. $p^{-ed}$-linear map).
	\end{remark}
	
	\begin{defn}[Cartier modules]
		\label{def:cartiermodule}
		Let $R$ be a ring, and $e$ be a nonnegative integer.
		\begin{enumerate}
			\item A Cartier module (of degree $e$) is a pair $(M, \phi)$, where $M$ is an $R$-module and $\phi$ is a $p^{-e}$-linear map $F^e_* M \to M$, called the structural map.
			
			\item A morphism of Cartier modules $h: (M, \phi) \to (N, \psi)$ is an $R$-module homomorphism $h: M \to N$ that is compatible with both structural maps; i.e., the diagram
			\[ \begin{tikzcd}
				F^e_* M \ar[r, "F^e_* h"] \ar[d, "\phi"] & F^e_* N \ar[d,, "\psi"] \\
				M \ar[r, "h"] & N
			\end{tikzcd} \]
			
			commutes.
			
			\item A Cartier submodule of a Cartier module $(M ,\phi)$ is an $R$-submodule $N$ of $M$ such that $\phi (F^e_* N) \subseteq N$, together with the structural map $\phi|_N$.
			
			\item A Cartier module $(M, \phi)$ is $F$-pure if $\phi$ is surjective.
		\end{enumerate}
	\end{defn}
	
	\begin{defn}[Modules with Frobenius action] 
		\label{def:rfmodule}
		We use the notation of Definition \ref{def:cartiermodule}.
		\begin{enumerate}
			\item A module with ($e$-iterated) Frobenius action, or an $R[F^e]$-module, is a pair $(M, \phi)$, where $M$ is an $R$-module and $\phi$ is a $p^e$-linear map $M \to F^e_* M$. Usually, we pick $\phi$ to be the Frobenius map (defined appropriately).
			
			\item A morphism of modules with Frobenius action is defined analogously as above.
			
			\item A $\phi$-stable submodule is an $R$-submodule $N$ of $M$ such that $\phi (N) \subseteq F^e_* N$.
		\end{enumerate}
	\end{defn}
	
	Our main examples of Cartier modules and modules with Frobenius action will be the cohomologies of the dualizing complex $\mathcal{H}^{-i} (\wxdot{R})$ and the local cohomology modules $\him (R)$ respectively. Indeed, the $\mathcal{H}^{-i} (\wxdot{R})$ come with the $p^{-e}$-linear Grothendieck trace map $T^e: F^e_* \mathcal{H}^{-i} (\wxdot{R}) \to \mathcal{H}^{-i} (\wxdot{R})$ obtained by applying the Grothendieck duality functor to the Frobenius map $F^e: R \to F^e_* R$. On the other hand, the local cohomology modules $\him (R)$ come with a natural Frobenius action $F^e$ obtained by applying the functor $\him (-)$ to the Frobenius map $F^e_* R : R \to F^e_* R$ and identifying $F^e_* \him (R) \cong \him (F^e_* R)$.
	
	\begin{remark}
		\label{rem:matlisdual}
		If $(R, \emm)$ is local and complete, then the Matlis dual of $\wx{R} = \mathcal{H}^{- \dim R} (\wxdot{R})$ is (isomorphic to) the top local cohomology module $\hdm[\dim R] (R)$. If $(R, \emm)$ is local but not complete, then one has to be careful because the double Matlis dual of a Noetherian $R$-module $M$ is in general its $\emm$-adic completion $\widehat{M}$. As such, it may create new submodules over $\widehat{R}$ but not over $R$.
	\end{remark}
	
	\subsection{Anti-nilpotence and Frobenius Singularities}
	
	In this section, we define notions of anti-nilpotence and relate them to singularities in positive characteristic. Some standard references for singularities in positive characteristic are \cite{MP21}, \cite{SS26}, \cite{TW15}.
	
	We first define some of the more ``classical" $F$-singularities.
	
	\begin{defn}
		A ring $R$ is $F$-split or $F$-pure if the Frobenius map $F: R \to F_* R$ splits, or equivalently that there is a surjective $p^{-e}$-linear map $\phi: F^e_* R \to R$ for all $e$. It is $F$-injective if for all maximal ideals $\emm$ of $R$, the Frobenius action on local cohomology $\him (R)$ is injective for all $i$ and all maximal ideals $\emm$ of $R$.
	\end{defn}
	
	\begin{remark}
		\label{rem:dualfinjective}
		By duality, being $F$-injective is equivalent to the surjectivity of the Frobenius trace $T^e_R: F^e_* \mathcal{H}^{i} (\wxdot{R}) \to \mathcal{H}^{i} (\wxdot{R})$ for all $i$. This follows from faithful exactness of Matlis duality.
	\end{remark}
	
	\begin{defn}
		\label{def:antinilpotence}
		\begin{enumerate}
			\item A ring $R$ is $F$-anti-nilpotent if for all maximal ideals $\emm$ of $R$, for all nonnegative integers $i$, and all $F$-stable submodules $N$ of $\him (R)$, the induced Frobenius action $\him (R)/N \to F_* (\him (R)/N)$ is injective.
			
			\item A Cartier module $(M, \phi)$ is Cartier anti-nilpotent if every Cartier submodule $(N, \phi|_N)$ of $(M, \phi)$ is $F$-pure. A ring $R$ is Cartier antinilpotent if all $(\mathcal{H}^{-i} (\wxdot{R}), T)$ are Cartier antinilpotent.
		\end{enumerate}
	\end{defn}
	
	We state without proof some relevant properties of $F$-antinilpotence and Cartier antinilpotence.
	
	\begin{remark}
		\label{rem:antinilpotenceremarks}
		\begin{enumerate}
			\item It is clear from the definitions that both $F$-anti-nilpotence and Cartier anti-nilpotence imply $F$-injectivity. Indeed, the first part follows from letting $N = 0$, while the second part follows from Remark \ref{rem:dualfinjective}.
			
			\item Suppose $(R, \emm)$ is local. Matlis duality says something even stronger than the equivalence in \ref{rem:matlisdual}. Indeed, a Cartier submodule $N$ of $(M, \phi)$ is $F$-pure if and only if its Matlis dual $N^{\vee}$ has injective Frobenius action. This shows that $F$-anti-nilpotence implies Cartier anti-nilpotence. If $R$ is complete, then applying Matlis duality again shows that $F$-anti-nilpotence and Cartier anti-nilpotence are equivalent. However, if $R$ is not complete, by \ref{rem:matlisdual}, there could be an $F$-stable submodules of some $\him (R)$ that is not the Matlis dual of a Cartier submodule of $\mathcal{H}^{-i} (\wxdot{R})$ (cf. \cite[Chapter 2, Exercise 2.5]{SS26}).
		\end{enumerate}
	\end{remark}
	
	\begin{prop}
		\label{prop:fpureantinil}
		\cite[Theorem 1.1]{Ma14} $F$-pure rings are $F$-antinilpotent (and hence also Cartier antinilpotent).
	\end{prop}
	
	\begin{prop}
		\label{prop:cartierlocal}
		\cite[Chapter 2, Lemma 5.24]{SS26} Cartier antinilpotence is a local property. In other words, $R$ is Cartier antinilpotent if and only if $R_{\pe}$ is Cartier antinilpotent for all prime ideals $\pe$ of $R$.
	\end{prop}
	
	Putting all this together, we have the following chain of implications:
	\[ F\text{-split} \Rightarrow F\text{-anti-nilpotent} \Rightarrow \text{Cartier anti-nilpotent} \Rightarrow F\text{-injective} \]
	
	Thus, both $F$-anti-nilpotence and Cartier anti-nilpotence are notions of singularities in between $F$-purity and $F$-injectivity.
	
	\section{Setup and Auxiliary Computations}
	
	We set up the construction of the counterexample in this section, as well as prove certain relevant properties.
	
	\subsection{The Ring, the Ideal, and Basic Properties}
	We set up some notation. Define the following rings:
	\[ k = \Fp, \hspace{10 pt} A = k \llbracket x, t \rrbracket, S = k \llbracket x, t, Y \rrbracket = A \llbracket Y \rrbracket. \]
	
	We now define the polynomial
	\begin{equation}
		\label{eq:f}
		f (Y) = (Y - t^{p - 1})(Y^p - x) + t^{p} = Y^{p + 1} - t^{p - 1} Y^p - xY + t^{p - 1} (x + t),
	\end{equation}
	
	with $B = S/ (f) = A[Y]/ (f)$. We finally define the ring $R$ as the fiber product $R = S \times _B A$, where $S \to B$ is the quotient $S \to S/ fS \cong B$ and $A \to B$ is the natural inclusion. Another way to express $R$ is as the subring
	\[ R = \{ (s, a) \in S \times A: s \hspace{-6pt}\mod f = a \} = A + fS \subseteq S. \]
	
	This characterization of $R$ makes it easy to see that $R$ is local with unique maximal ideal $\emm = tA + xA + uS$, and $R/fS \cong A$. \begin{remark}
		\label{rem:expansionofm}
		It is easy to see that:
		
		\begin{itemize}
			\item $\emm A = t A + xA =: \emm_A$ 
			
			\item $\sqrt{\emm S} = tS + xS + YS =: \emm_S$ (hence also $\sqrt{\emm B} = tB + xB + YB =: \emm_B$).
		\end{itemize}  
		
		To see the second equality, note that $f \mod (t, x) = Y^{p + 1}$, so 
		\[ \emm S = tS + xS + fS = tS + xS + Y^{p + 1} S. \]
	\end{remark}
	
	Let $\pe = tA + fS \subseteq A + fS = R$. This is a prime ideal of $R$ because $R/ \pe = A/ tA \cong k \llbracket x \rrbracket$, which is a domain. 
	
	\begin{remark}
		\label{rem:expansionofp}
		Similarly to Remark \ref{rem:expansionofm}, we can easily see that:
		\begin{itemize}
			\item $\pe A = t A$ 
			
			\item $\sqrt{ \pe S} = \sqrt{tS + f S}$ has two primes lying over it, namely $\qu_1 := tS + fS + YS = tS + YS$ and $\qu_2 := tS + fS + (Y^p - x) S = tS + (Y^p - x) S$.
			
			\item The ideals $\qu_1 B$ and $\qu_2 B$ are the two primes lying over $\pe B$.
		\end{itemize}
	\end{remark}
	
	We record some basic facts about $R$ and $f$.
	
	\begin{lemma}
		\label{lemma:basicfacts}
		With notation as above,
		\begin{enumerate}
			\item $B$ is a free $A$-module of rank $p + 1$ with basis $\{ 1, Y, \dots, Y^p \}$. Similarly, $S$ is a finitely-generated $R$-module with generating set $\{ 1, Y, \dots, Y^p \}$.
			
			\item $R$ is a Noetherian Cohen-Macaulay domain.
			
			\item $R$ is $\emm$-adically complete.
		\end{enumerate}
	\end{lemma}
	
	\begin{proof}
		\begin{enumerate}
			\item Trivial.
			
			\item By definition of $R$, we have a short exact sequence of $R$-modules
			\begin{equation}
				\label{eq:sesforr}
				0 \to R \to S \oplus A \to B \to 0.
			\end{equation}
			
			Taking the long exact sequence of local cohomology with respect to $\emm$ and using Remark \ref{rem:expansionofm} and freeness of $B$ over $A$ in (1) shows us that $R$ is Cohen-Macaulay. That $R$ is a domain is trivial.
			
			\item The exact sequence in Equation \ref{eq:sesforr} gives us
			\[ \xhat{R} = \xhat{S} \times _{\xhat{B}} \xhat{A}, \]
			
			where the completions are all with respect to $\emm$. As $S,$ and $A$ are all finitely-generated $R$-modules, by Remark \ref{rem:expansionofm} and \cite[\href{https://stacks.math.columbia.edu/tag/07N9}{Tag 07N9}]{stacks-project},
			\[ \xhat{S} = S^{\xhat{\emm_S}} = S \]
			
			and similarly $\xhat{A} = A$. For $B$, notice that $B$ is $xB + tB$-adically complete. Then the definition of $f$ implies that $Y^{p + 1}B \subseteq xB + tB \subseteq \emm_B$. Hence, the filtrations determined by the sequences $\{ \emm_B^n \}$ and $\{ (xB + tB)^n \}$ are cofinal, showing $\xhat{B} = B$. Hence, $\xhat{R} \cong R$.
		\end{enumerate}
	\end{proof}
	
	\begin{lemma}
		\label{lem:irred}
		$f$ is irreducible and separable over $A$ and $K (A)$.
	\end{lemma}
	
	\begin{proof}
		That $f$ is separable follows from $f' (Y) = Y^p - x \neq 0$. To show that $f$ is irreducible over $K (A)$, we make the change of coordinates
		\[ y = Y - t^{p - 1}, \hspace{10 pt} X = x - t^{p (p - 1)}, \hspace{10 pt} w = y^p - X \]
		
		so that $f$ becomes $wy + t^p$ in $k \llbracket t, y, w \rrbracket \cong S$. This shows irreducibility.
	\end{proof}
	
	We will compute the Galois group of $f$ over $K (A)$, which will be used in Section 4.
	
	\begin{prop}
		\label{prop:galoisgroup}
		The Galois group of $f$ over $K (A)$ is isomorphic to $\pgl_2 (\Fp)$.
	\end{prop}
	
	\begin{proof}
		Let $M$ be the splitting field of $f$ over $K (A)$ with Galois group $G$, and $\Gamma = \{ \dott{\gamma}{p + 1} \}$ be the roots of $f$ in $M$. We will need two lemmas.
		
		\begin{lemma}
			\label{lem:pgl2}
			$G$ embeds into $\pgl_2 (\Fp)$ as a subgroup acting transitively as permutations on the elements of $\PP{1}{\Fp}$.
		\end{lemma}
		
		\begin{proof}[Proof of Lemma \ref{lem:pgl2}]
			The defining equation of $f$ implies that
			\begin{equation}
				\label{eq:frobmobius}
				\gamma_i^p = x - \frac{t^p}{\gamma_i - t^{p - 1}} = \frac{x\gamma_i - t^{p - 1} x - t^p}{\gamma_i - t^{p - 1}}.
			\end{equation}
			
			for all $i$. Define the Mobius transformation $\varphi \in \pgl_2 (\Fp)$ corresponding to the matrix
			\[ \begin{bmatrix}
				x & - t^{p - 1} x - t^p \\
				1 & -t^{p - 1}
			\end{bmatrix}. \]
			
			Equation \ref{eq:frobmobius} implies $\varphi (\gamma_i) = \gamma_i ^p$ for all $i$. Now, given four roots $\gamma_i, \gamma_j, \gamma_{\ell}, \gamma_m$ of $f$ in $M$, the cross-ratio is unchanged under Mobius transformations. Combining this with equation \ref{eq:frobmobius} gives
			\[ [\gamma_i, \gamma_j; \gamma_{\ell}, \gamma_m]^p = [\gamma_i^p, \gamma_j^p; \gamma_{\ell}^p, \gamma_m^p] = [\varphi(\gamma_i), \varphi(\gamma_j); \varphi(\gamma_{\ell}), \varphi(\gamma_m)] = [\gamma_i, \gamma_j; \gamma_{\ell}, \gamma_m]. \]
			
			Hence, the cross-ratio of any four roots $\gamma_i, \gamma_j, \gamma_{\ell}, \gamma_m$ is in $\Fp$. This allows us to identify the roots of $f$ in $M$ with $\PP{1}{\Fp[p]}$ as follows. Fix three roots $\gamma_1, \gamma_2, \gamma_3$. Let $\psi$ be the Mobius transformation 
			\[ \psi (\gamma) = \frac{(\gamma - \gamma_2)(\gamma_3 - \gamma_1)}{(\gamma - \gamma_1)(\gamma_3 - \gamma_2)}. \]
			
			Then $\psi$ sends $\gamma_1 \mapsto \infty$, $\gamma_2 \mapsto 0, \gamma_3 \mapsto 1$, and $\gamma_i \mapsto [\gamma_i, \gamma_3; \gamma_2, \gamma_1]$ for $i \neq 1,2 , 3$ and is a bijection $\Gamma \to \PP{1}{\Fp}$.
			
			Fix $\sigma \in G$, and let $\psi^{\sigma}$ be the Mobius transformation 
			\[ \psi ^{\sigma} (\gamma) = \frac{(\gamma - \sigma(\gamma_2))(\sigma(\gamma_3) - \sigma(\gamma_1))}{(\gamma - \sigma(\gamma_1))(\sigma(\gamma_3) - \sigma(\gamma_2))}. \]
			
			Then since $\psi (\gamma_i) \in \PP{1}{\Fp[p]}$ for all $i$ and $\sigma$ fixes $\Fp$, we have
			\[ \psi ^{\sigma} (\sigma (\gamma_i)) = \sigma (\psi (\gamma_i)) = \psi (\gamma_i) \]
			
			for all $i$. Let $\rho (\sigma) = \psi \circ (\psi^{\sigma})^{-1}$. Then $\rho: G \to \pgl_2 (M)$ is injective, and we have a commutative diagram
			\[ \begin{tikzcd}
				\Gamma \ar[r, "\sigma"] \ar[d, "\psi"] & \Gamma \ar[d, "\psi"] \\
				\PP{1}{\Fp} \ar[r, "\rho (\sigma)"] & \PP{1}{\Fp}
			\end{tikzcd} \]
			
			for all $\sigma \in G$. In particular, $\rho (\sigma) (\PP{1}{\Fp}) = \PP{1}{\Fp}$ for all $\sigma \in G$. Now, the stabilizer of $\PP{1}{\Fp} \subseteq \PP{1}{M}$ inside $\pgl_2 (M)$ is easily seen to be $\PP{1}{\Fp}$. Hence, $\rho$ is a group embedding $G \hookrightarrow \pgl_2 (\Fp)$.
		\end{proof}
		
		\begin{lemma}
			\label{lem:containsorderp}
			$G$ contains an element of order $p$.
		\end{lemma}
		
		\begin{proof}[Proof of Lemma \ref{lem:containsorderp}]
			By Lemma \ref{lem:factorizationoff}, $f$ factors over $k ((x)) ((t)) = K (\xhat{A_{\pe}})$ as a product of a linear factor and a degree $p$ factor. Hence, if $M'$ is the splitting field of $f$ over $k ((x)) ((t))$ with Galois group $G'$, then $G'$ contains an element of order $p$. Finally, by \cite[Chapter 2, Proposition (9.6)]{Neu99}, $G'$ embeds into $G$.
		\end{proof}
		
		These two lemmas imply that $p(p+1)$ divides $|G|$. If $p = 2$, then since $|\pgl_2 (\Fp[2])| = 6$, we must have $G \cong \pgl_2 (\Fp[2])$. Thus, now suppose $p$ is odd. The element $\sigma$ of order $p$ guaranteed by Lemma \ref{lem:containsorderp} must necessarily be a $p$-cycle because $|\pgl_2 (\Fp)| = p (p^2 - 1)$. By possibly conjugating $G$ inside $\pgl_2 (\Fp)$, we may assume that $\sigma$ is represented by
		\[ \begin{bmatrix}
			1 & 1 \\
			0 & 1
		\end{bmatrix} \]
		
		in $\pgl_2 (\Fp)$ that fixes $\infty$ and sends $\gamma \mapsto \gamma + 1$ in $\Fp$. By transitivity of $G$, there exists $\sigma' \in G$ that such that $\sigma' (\infty) = 0$. Then the element $\sigma' \sigma (\sigma')^{-1}$ fixes 0 and so is represented by 
		\[ \begin{bmatrix}
			1 & 0 \\
			a & 1
		\end{bmatrix} \]
		
		for some $a \in \Fp$. Hence, as $\sigma$ and $\sigma' \sigma (\sigma')^{-1}$ generate $\psl_2 (\Fp)$, this shows that $G$ must contain $\psl_2 (\Fp)$. 
		
		It remains to prove that $G \neq \psl_2 (\Fp)$. Indeed, by \cite[Chapter 3, Theorem (3.2)  a. and Chapter 7, Exercise 5.8]{CLO05}, the discriminant of $f$ (as an element of $M$) is
		\[ \Delta_f = (-1)^{\frac{(p + 1)p}{2}} \text{Res} (f, f') = (-1)^{\frac{(p + 1)p}{2}} \prod_{i = 1}^{p + 1} f' (\gamma_i) = (-1)^{\frac{(p + 1)p}{2}} \prod_{i = 1}^{p + 1} \frac{-t^p}{\gamma_i - t^{p - 1}} = (-1)^{\frac{(p + 1)p}{2}} \frac{t^{(p + 1)p}}{f(t^{p - 1})} = (-1)^{\frac{(p + 1)p}{2}} t^{p^2}. \]
		
		Notice that $\Delta_f$ is not the square of an element of $K (A)$, since $p$ is odd. Hence, by \cite[Lemma 103]{Rot98}, $G$ is not contained in $A_{p + 1}$, the alternating group on $p + 1$ elements. Finally, since $\psl_2 (\Fp)$ acts as even permutations on the elements of $\PP{1}{\Fp}$ and $[\pgl_2 (\Fp): \psl_2 (\Fp)] = 2$, we are done.
	\end{proof}
	
	Our last lemma in this section says that the only primes where $B$ can ramify are the ones that lie over $t$.
	
	\begin{lemma}
		\label{lem:etaleafterinvertingt}
		$B[t^{-1}]$ is finite \'{e}tale over $A[t^{-1}]$.
	\end{lemma}
	
	\begin{proof}
		Clearly $B[t^{-1}]$ is flat over $A[t^{-1}]$. By the conormal exact sequence \cite[Proposition II.8.4A]{Hartshorne77}, $\oak{B[t^{-1}]}{A [t^{-1}]}$ is (isomorphic to) the cokernel of the multiplication by $f' (Y) = Y^p - x$ map on $B [t^{-1}]$. In $B$, we have $f (Y) = 0$, or $(Y - t^{p - 1}) (Y^p - x) = - t^p$. Hence, $f' (Y)$ is invertible in $B [t^{-1}]$, with $(f'(Y))^{-1} = - t^{-p} (Y - t^{p - 1}) \in B[t^{-1}]$. Thus, the multiplication by $f' (Y)$ map is bijective on $B [t^{-1}]$, and so $\oak{B[t^{-1}]}{A [t^{-1}]} = 0$. We are done by \cite[Exercise III.10.3]{Hartshorne77}.
	\end{proof}
	
	\subsection{The Completions of the Localizations at $\pe$} 
	
	One of the key steps in the proof of Theorem \ref{thm:notlocalize} relies on finding an explicit nonzero element $\eta$ in a quotient of $\hdm[2] (\widehat{R_{\pe}})$ such that $\eta^p = 0$. We will need to factor $f$ over $\widehat{A_{\pe}}$ to find this element. As such, we will record all relevant computations of the completions at $\pe$. Here, $\xhat{(-)}$ means completion at the ideal $\pe R_{\pe}$.
	
	\begin{lemma}
		\label{lem:factorizationoff}
		Over $\xhat{A_{\pe}} \cong k ((x)) \llbracket t \rrbracket$ and $k((x))((t))$ with $t$-adic valuation $\nu_t$, $f$ factors as $(Y - \alpha) g (Y)$, where:
		\begin{itemize}
			\item $\nu_t (\alpha) = p - 1$
			
			\item $g(Y) = Y^p + \beta_{p - 1} Y^{p - 1} + \dots + \beta_1 Y + \beta_0$ is irreducible over $\xhat{A_{\pe}}$, where $\nu_t (\beta_i) \ge p$ for $1 \le i \le p - 1$, and $\beta_0 \equiv -x \hspace{-5 pt} \mod t^{p - 1} \xhat{A_{\pe}}$. 
		\end{itemize}
	\end{lemma}
	
	\begin{proof}
		That $\xhat{A_{\pe}} \cong k ((x)) \llbracket t \rrbracket$ follows from Remark \ref{rem:expansionofp}. Note that $f(Y) \equiv Y (Y^p - x) \hspace{-5 pt}\mod t^{p - 1} \xhat{A_{\pe}}$ factors into coprime irreducible factors. Since $\xhat{A_{\pe}}$ is a Henselian DVR with uniformizer $t$ \cite[\href{https://stacks.math.columbia.edu/tag/04GM}{Tag 04GM}]{stacks-project}, this factorization lifts to a factorization 
		\[ f(Y) = (Y - \alpha) \underbrace{(Y^p + \beta_{p - 1} Y^{p - 1} + \dots + \beta_1 Y + \beta_0)}_{g (Y)} \]
		
		over $\xhat{A_{\pe}}$, where $Y - \alpha \equiv Y \hspace{-5 pt} \mod t^{p - 1} \xhat{A_{\pe}}$ and $g(Y)$ is irreducible with $g (Y) \equiv Y^p - x \hspace{-5 pt} \mod t^{p - 1} \xhat{A_{\pe}}$. In particular, this shows that $\alpha \in t^{p - 1} \xhat{A_{\pe}}$, $\beta_i \in t^{p - 1} \xhat{A_{\pe}}$ for $1 \le i \le p - 1$, and $\beta_0 \equiv -x \hspace{-5 pt} \mod t^{p - 1} \xhat{A_{\pe}}$. Expanding this factorization of $f$ and comparing this with Equation \ref{eq:f} gives
		\begin{equation}
			\label{eq:coeffs}
			\begin{cases}
				- \alpha \beta_0 = t^{p - 1} (x + t) \\
				\beta_{p - 1} = \alpha -t^{p - 1} \\
				\beta_i = \alpha \beta_{i + 1} \text{ for } 1 \le i \le p - 2 \\
			\end{cases}
		\end{equation}
		
		The first equation  of Equation \ref{eq:coeffs} implies that $\alpha \beta_0 =\equiv -x t^{p - 1} \hspace{-5 pt} \mod t^p \xhat{A_{\pe}}$. Since $\beta_0$ is a unit in $\xhat{A_{\pe}}$, we obtain $\alpha \equiv t^{p - 1} \hspace{-5 pt} \mod t^p \xhat{A_{\pe}}$, or $\nu_t (\alpha) = p - 1$. This shows the first bullet point.
		
		We now prove the second bullet point. Since $\alpha$ is a root of $f$, we have $(\alpha - t^{p - 1}) (\alpha ^p - x) = - t^p$ (in $\xhat{A_{\pe}}$). Notice that the first factor on the left side is exactly $\beta_{p - 1}$, while the second factor is a unit in $\xhat{A_{\pe}}$. Hence, $\beta_{p - 1}$ is $t^p$ times a unit of $\xhat{A_{\pe}}$, proving $\nu_t (\beta_{p - 1}) = p$. That $\nu_t (\beta_i) \ge p$ for $1 \le i \le p - 1$ follows from the second case of Equation \ref{eq:coeffs}.
	\end{proof}
	
	We now compute the completions $\xhat{S_{\pe}}, \xhat{B_{\pe}},$ and $\xhat{R_{\pe}}$.
	
	\begin{prop}
		$\xhat{R_{\pe}} \cong T_1 \times _{T_3} T_2$, where 
		\[ T_1 = \xhat{A_{\pe}} \llbracket Y \rrbracket, \hspace{10 pt} T_2 = k (( Y )) \llbracket t, Y^p - x \rrbracket, \hspace{10 pt} T_3 = \xhat{A_{\pe}} [Y]/ g (Y)\xhat{A_{\pe}} [Y]. \]
	\end{prop}
	
	\begin{proof}
		We will first compute the completions $\xhat{S_{\pe}}$ and $\xhat{B_{\pe}}$. By Remark \ref{rem:expansionofp} and \cite[\href{https://stacks.math.columbia.edu/tag/07N9}{Tag 07N9}]{stacks-project}, we have 
		\[ \xhat{S_{\pe}} \cong S_{\qu_1} ^{\wedge_{\qu_1}} \times S_{\qu_2} ^{\wedge_{\qu_2}} \cong \underbrace{k (( x)) \llbracket t, Y \rrbracket}_{T_1} \times \underbrace{k (( Y )) \llbracket t, Y^p - x \rrbracket}_{T_2}. \]
		
		On the other hand, by Lemma \ref{lem:factorizationoff}, flatness of completion, and the Chinese Remainder Theorem, we have
		\[ \xhat{B_{\pe}} = \xhat{S_{\pe}} / f \xhat{S_{\pe}} \cong \frac{T_1}{(Y - \alpha) T_1} \times \frac{T_2}{g(Y) T_2} \cong \xhat{A_{\pe}} \times \underbrace{\frac{\xhat{A_{\pe}} [ Y ]}{g(Y) \xhat{A_{\pe}} [ Y ]}}_{T_3}. \]
		
		The natural quotient map $\xhat{S_{\pe}} \to \xhat{B_{\pe}}$ is given explicitly by 
		\begin{equation}
			\label{eq:stob}
			(h_1, h_2) \mapsto (h_1 \hspace{-5 pt} \mod (Y - \alpha) T_1, h_2 \hspace{-5 pt} \mod g(Y) T_2) = (h_1 \hspace{-5 pt} \mod (Y - \alpha) T_1, h_2 \hspace{-5 pt} \mod g(Y) \xhat{A_{\pe}} [ Y ]).
		\end{equation}
		
		Finally, we have $\xhat{R_{\pe}} \cong \xhat{S_{\pe}} \times _{\xhat{B_{\pe}}} \xhat{A_{\pe}}$, where the map $\xhat{S_{\pe}} \to \xhat{B_{\pe}}$ is given in Equation \ref{eq:stob} and the map $\xhat{A_{\pe}} \to \xhat{B_{\pe}}$ is the natural inclusion. We write this down more explicitly:
		\[ \begin{aligned}
			\xhat{R_{\pe}} &\cong \{ (s_1, s_2, a) \in T_1 \times T_2 \times \xhat{A_{\pe}} : s_1 \hspace{-5 pt} \mod (Y - \alpha) T_1 = s_2 \hspace{-5 pt} \mod g(Y) T_2 = a \} \\
			&\cong \{ (s_1, s_2) \in T_1 \times T_2: s_1 \hspace{-5 pt} \mod (Y - \alpha) T_1 = s_2 \hspace{-5 pt} \mod g(Y) T_2 \} \\
			&\cong T_1 \times _{T_3} T_2.
		\end{aligned} \]
	\end{proof}
	
	\begin{remark}
		\label{rem:branch}
		The scheme $\spec \xhat{R_{\pe}}$ has two branches, corresponding to the (Specs of the) images of the natural maps $\pi_1: \xhat{R_{\pe}} \to T_1$ and $\pi_2: \xhat{R_{\pe}} \to T_2$. The map $\pi_1$ is surjective. However, the map $\pi_2$ is not surjective; its image is $B_2 := \{ s \in T_2: s \hspace{-5 pt} \mod g(Y) \in \xhat{A_{\pe}} \} = T_2 \times _{T_3} \xhat{A_{\pe}}$.
	\end{remark}
	
	\begin{remark}
		\label{rem:rootzofg}
		We have isomorphisms $k ((Y)) \llbracket t \rrbracket \cong T_3 \cong \xhat{A_{\pe}} [z]$ for some root $z$ in the splitting field of $g(Y)$ over $k (( x, t ))$. Furthermore, $z$ is invertible in $T_3$ because the constant term $\beta_0$ of $g (Y)$ is a unit in $\xhat{A_{\pe}}$ (cf. Lemma \ref{lem:factorizationoff}). Note that $g$ is generically separable over $\xhat{A_{\pe}}$, but 
		$g \mod t \xhat{A_{\pe}} = Y^p - x$ is purely inseparable over $k (( x ))$.
	\end{remark}
	
	\begin{remark}
		\label{rem:expansionofprp}
		Let $\emm' := \pe \xhat{R_{\pe}}$, the unique maximal ideal of $\xhat{R_{\pe}}$. Similarly to Remarks \ref{rem:expansionofm} and \ref{rem:expansionofp}, we can easily see that:
		\begin{itemize}
			\item $\emm' T_2 = \pe T_2 = t T_2 + (Y^p - x) T_2$ 
			
			\item $\emm' T_3 = t \xhat{A_{\pe}} T_3 + f \xhat{B_{\pe}} T_3 = tT_3$. The last equality follows from the fact that $f$ maps to zero.
			
			\item $\emm' \xhat{A_{\pe}} = \pe \xhat{A_{\pe}} = t \xhat{A_{\pe}}$
		\end{itemize}
	\end{remark}
	
	\subsection{Induced Frobenius Trace Maps} 
	
	In this subsection, we describe explicitly the Frobenius trace maps on $A$ and $B$ that we will use in the subsequent sections. Our results here will be over more general settings.
	
	\begin{remark}
		Frobenius is functorial; i.e., for any positive integer $e$ and any ring map $\iota: A \to B$, we have a commutative diagram
		\[ \begin{tikzcd}
			A \ar[r, "\iota"] \ar[d, "F^e_A"] & B \ar[d, "F^e_B"] \\
			F^e_* A \ar[r, "F^e_* \iota"] & F^e_* B
		\end{tikzcd} \]
		
		Now suppose $\iota$ is a finite ring extension. Apply $\hom _A (- , \wx{A})$ to this diagram to obtain
		\[ \begin{tikzcd}
			\wx{F^e_* B} = \hom _A (F^e_* B, \wx{A}) \ar[r, "(-) \circ F^e_* \iota"] \ar[d, "(-) \circ F^e_B"] & \hom _A (F^e_* A, \wx{A}) = \wx{F^e_* R} \ar[d, "(-) \circ F^e_A"] \\
			\wx{B} = \hom _A (B, \wx{A}) \ar[r, "(-) \circ \iota"] & \hom _A (A, \wx{A})
		\end{tikzcd} \]
	\end{remark}
	
	\begin{remark}
		\label{rem:traceonregularrings}
		Let $A = k \llbracket \dott{x}{n} \rrbracket$, with $k$ a perfect field. We can describe the Frobenius trace $T^e_A: F^e_* \wx{A} \to \wx{A}$ explicitly. A standard basis for $F^e_* A$ over $A$ is the set 
		\[ \{ F^e_* \mathbf{x}^{\mathbf{a}}: \mathbf{x}^{\mathbf{a}} = \mmial{x}{a}{n}, 0 \le a_i \le p^e - 1 \}. \]
		
		We can then choose $T^e_A$ as the $A$-linear map such that 
		\[ T^e_A (F^e_* \mathbf{x}^{\mathbf{a}}) = \begin{cases}
			1 & \text{ if } a_1 = \dots = a_n = p^e - 1 \\
			0 & \text{ otherwise.}
		\end{cases} \]
		
		More generally, if $(A, \emm)$ is an $n$-dimensional regular local ring with regular system of parameters $\dott{x}{n}$, then the Frobenius trace satisfies $T^e_A (F^e_* x_1^{p^e - 1} \dots x_n^{p^e - 1} A) = A$.
	\end{remark}
	
	We now describe explicitly a choice for the Frobenius trace on $B$ in terms of the one for $A$.
	
	\begin{prop}
		\label{prop:evaldiagram}
		Let $A$ be (quasi-)Gorenstein, and $B$ be a finite ring extension of $A$. Then for each positive integer $e$, we have a commutative diagram
		\[ \begin{tikzcd}
			F^e_* \wx{B} \ar[rr, "\text{eval at } F^e_* 1"] \ar[d, "T^e_B"] & & F^e_* \wx{A} \ar[d, "T^e_A"] \\
			\wx{B} \ar[rr, "\text{eval at } 1"] & & \wx{A}
		\end{tikzcd} \] 
		
		where we identify $\wx{B} = \hom _A (B, \wx{A})$ and similarly for $F^e_* \wx{B}$ and $F^e_* \wx{A}$. 
	\end{prop}
	
	\begin{proof}
		For simplicity, we assume $e = 1$; the proof works for all positive integers $e$. We now need two lemmas.
		\begin{lemma}
			\label{lemma:homtensorwR}
			There is a commutative diagram of $A$-modules
			\[ \begin{tikzcd}
				\hom _A (F_* A, \wx{A}) = \wx{F_* A} \ar[r, "\sim"] \ar[d, "(-) \circ F_A"] & F_* \wx{A} \ar[d, "T_A"] \\
				\hom _A (A, \wx{A}) \ar[r, "\text{eval at } 1"] & \wx{A}
			\end{tikzcd}  \]
		\end{lemma}
		
		\begin{proof}[Proof of Lemma]
			We first explicitly compute the isomorphism in the top row. We pick $A = \wx{A}$. Then we have a chain of isomorphisms
			\[ \begin{aligned}
				\wx{F_* A} = \hom _A (F_* A, A) &\cong \hom _A (F_* A \otimes _{F_* A} F_* A, A) \\
				&\cong \hom _{F_* A} (F_* A, \hom _A (F_* A, A)) \\
				&\cong \hom _{F_* A} (F_* A, F_* A) \\
				&\cong F_* A = F_* \wx{A}.
			\end{aligned} \]
			
			The second isomorphism uses Hom-Tensor Adjunction, the third isomorphism uses the isomorphism in Remark \ref{rem:tracegenerates}, and the last isomorphism is evaluation at $F_* 1$. We now explicitly determine where an element $\varphi \in \wx{F_* A}$ is sent to via this chain of isomorphisms:
			\[ \begin{aligned}
				\varphi & \mapsto (\psi: F_* s \otimes F_* s' \mapsto \varphi (F_* (ss'))) \\
				&\mapsto (\tau: F_* s \mapsto (F_* s' \mapsto \psi (F_* s \otimes F_* s') = \varphi (F_* (ss')))) \text{ or } (\tau: F_* s \mapsto (\varphi \circ F_* s)) \\
				&\mapsto (\upsilon: F_* s \mapsto F_* s'' \text{ where } \varphi \circ F_* s = T_R \circ F_* s'') \\
				&\mapsto \upsilon (F_* 1).
			\end{aligned}  \]
			
			We now show that the diagram commutes. Take $\varphi \in \wx{F_* A}$. Then going down and right gives
			\[ \varphi \mapsto (\varphi \circ F_A) (1) = \varphi (F_* 1). \]
			
			On the other hand, going right and down gives
			\[ \varphi \mapsto T_A (\upsilon (F_* 1)) = \varphi (F_* 1), \]
			
			because $\upsilon$ is exactly the map that sends $F_* 1$ to $F_* s''$ such that $\varphi \circ F_* 1 = T_A \circ F_* s''$. In other words, $\varphi = T_A \circ \nu (F_* 1)$. This finishes the proof.
		\end{proof}
		
		\begin{lemma}
			There is a commutative diagram of $B$-modules
			\[ \begin{tikzcd}
				F_* \wx{B} \ar[r, "\sim"] \ar[d, "T_B"] & \hom _A (F_* B, \wx{A}) = \wx{F_* B} \ar[d, "(-) \circ F_B"] \\
				\wx{B} \ar[r, "\id_{\wx{B}}"] & \wx{B}
			\end{tikzcd} \]
		\end{lemma}
		
		\begin{proof}[Proof of Lemma]
			We have a similar chain of isomorphisms
			\[ \begin{aligned}
				F_* \wx{B} = \hom _{F_* A} (F_* B, F_* A) &\cong \hom _{F_*A} (F_* B, \hom _A (F_* A, A)) \\
				&\cong \hom _A (F_* B \otimes _{F_* A} F_* A, A) = \wx{F_* B}.
			\end{aligned}  \]
			
			The first isomorphism comes from Remark \ref{rem:tracegenerates}, and the second isomorphism is Hom-Tensor Adjunction. We now detemine where this chain of isomorphisms sends $F_* \varphi \in F_* \wx{S}$:
			\[ \begin{aligned}
				F_* \varphi &\mapsto (\psi: F_* s \mapsto T_A \circ F_* (\varphi (s))) \\
				&\mapsto (\tau: F_* s \otimes F_* s' \mapsto \psi (F_* s) (F_* s') = (T_A \circ F_* (\varphi (s))) (F_* s') = T_A (F_* (\varphi (s) s'))) \\
				&= (\tau = T_A \circ F_* \varphi).
			\end{aligned} \]
			
			This is clearly $B$-linear. We are done by Definition \ref{def:trace}.
		\end{proof}
		
		With the two lemmas in place, we now form our commutative diagram:
		\[ \begin{tikzcd}
			F_* \wx{B} \ar[d, "T_B"] \ar[r, "\sim"] & \wx{F_* B} = \hom _A (F_* B, \wx{A}) \ar[r, "(-) \circ F_* \iota"] \ar[d, "(-) \circ F_B"] & \hom _A (F_* A, \wx{A}) = \wx{F_* A} \ar[d, "(-) \circ F_A"] \ar[r, "\sim"] & F_* \wx{A} \ar[d, "T_A"] \\
			\wx{B} \ar[r, "\id_{\wx{B}}"] & \wx{B} = \hom _A (B, \wx{A}) \ar[r, "(-) \circ \iota"] & \hom _A (A, \wx{A}) \ar[r, "\text{eval at } 1"] & \wx{A}
		\end{tikzcd} \]
		
		The bottom row is certainly evaluation at 1. It remains to show that the top row is evaluation at $F_* 1$. Indeed, let $F_* \varphi \in F_* \wx{B}$. Then the top row sends it to
		\[ F_* \varphi \mapsto T_A \circ F_* \varphi \mapsto (T_A \circ F_* \varphi)|_{F_* A} \mapsto (\psi: F_* s \mapsto T_A \circ F_* (\varphi (s))) \mapsto F_* \varphi \mapsto (F_* \varphi) (F_* 1), \]
		
		where the last three arrows come from the isomorphism $\wx{F_* A} \to F_* \wx{A}$ in the proof of Lemma \ref{lemma:homtensorwR}. This completes the proof.
	\end{proof}
	
	\begin{remark}
		\label{rem:traceofs}
		The diagram in Proposition \ref{prop:evaldiagram} holds more generally; the assumption that $A$ is Gorenstein is only made to choose $A = \wx{A}$ to simplify the proof.
	\end{remark}
	
	Now that we have the commutative diagram of \ref{prop:evaldiagram}, we can describe $T^e_B$ explicitly in terms of $T^e_A$. Indeed, for any $F^e_* \varphi \in F^e_* \wx{B}$ and any $s \in B$, we have 
	\begin{equation}
		\label{eq:inducedtrace}
		T^e_B (F^e_* \varphi) (F^e_* s) =  ((T^e_A \circ F^e_* \varphi) \circ F^e_B) (F^e_* s) = T^e_A (F^e_* (\varphi (s^{p^e}))).
	\end{equation}
	
	\begin{remark}
		\label{rem:fieldtrace}
		Suppose $A$ is a Noetherian normal domain, and $B = A [Y]/ (f)$ is a finite generically separable extension of $A$ that is a domain. We may identify $\wx{B} = \frac{1}{f'} B$. Then the natural map $T_{B/A} : \wx{B} \to \wx{A}$ can be identified with the restriction of the field trace $T_{K(B)/K(A)} : K (B) \to K (A)$, up to multiplication by a unit (cf. \cite[Chapter 5, Remark 7.23]{SS26}). If $T^e_A$ is the Frobenius trace for $\wx{A}$, then the Frobenius trace $T^e_B$ is the unique map making the following diagram commute.
		\[ \begin{tikzcd}
			F^e_* \wx{B} \ar[r, "F^e_* T_{B/A}"] \ar[d, "T^e_B"] & F^e_* \wx{A} \ar[d, "T^e_A"] \\
			\wx{B} \ar[r, "T_{B/A}"] & \wx{A}
		\end{tikzcd} \]
		
		In \cite[Definition 5.3]{ST14}, the $T^e_B$ above is also called the $T_{B/A}$-transpose of $T^e_A$. The $T^e_B$ given here is the same as the $T^e_B$ given in Proposition \ref{prop:evaldiagram} up to multiplication by a unit. We will use both Frobenius traces in different places in this paper.
	\end{remark}
	
	\section{$F$-Antinilpotence of $R$}
	
	The goal of this section is to prove the following.
	
	\begin{theorem}
		\label{thm:cartierantinilpotence}
		$R$ is $F$-anti-nilpotent.
	\end{theorem}
	
	To prove Theorem \ref{thm:cartierantinilpotence}, by Remark \ref{rem:antinilpotenceremarks}. (2) and Lemma \ref{lemma:basicfacts}. (2), it suffices to show that $R$ is Cartier anti-nilpotent. By Lemma \ref{lemma:basicfacts}., it suffices to look at the Cartier submodules of $\wx{R}$. The long exact sequence in cohomology of Equation \ref{eq:sesforr} gives us a short exact sequence
	\[ 0 \to \hdm[2] (B) / \hdm[2] (A) \to \hdm[3] (R) \to \hdm[3] (S) \to 0. \]
	
	Applying Matlis duality (which is an exact functor) and local duality (Proposition \ref{prop:localduality}) to this exact sequence produces an exact sequence 
	\begin{equation}
		\label{eq:canmoduleexactseq}
		0 \to \wx{S} \to \wx{R} \to \hom _R (\hdm[2] (B) / \hdm[2] (A), E) \to 0,
	\end{equation}
	
	where $E$ is the injective hull of $R/\emm$ as an $R$-module, and the map $\wx{S} \to \wx{R}$ is the Grothendieck dual of the inclusion $R \hookrightarrow S$. Thus, we can view $\wx{S}$ as an $R$-submodule of $\wx{R}$. By Proposition \ref{prop:localduality} and the fact that $B$ and $A$ are finitely-generated $R$-modules, the last nonzero entry in Equation \ref{eq:canmoduleexactseq} is
	\[ \begin{aligned}
		\hom _R (\hdm[2] (B) / \hdm[2] (A), E) &= \ker (\hom _R (\hdm[2] (B), E) \to \hom _R (\hdm[2] (A), E)) \\
		&\cong \ker (\hom _A (B, \wx{A}) \to \hom _A (A, \wx{A})) \\
		&\cong \ker (\wx{B} \to \wx{A}),
	\end{aligned} \]
	
	and the map $\wx{B} \to \wx{A}$ is the Grothendieck dual of the inclusion $A \hookrightarrow B$. Let $K := \ker (\wx{B} \to \wx{A})$. Then $K$ is clearly a Cartier $A$-submodule of $\wx{B}$, and so the Frobenius trace $T_B$ restricts to a map $T_B: F_* K \to K$. Our exact sequence shows that $\wx{R}$ is an extension of $K$ by $\wx{S}$. So, to determine the Cartier submodules of $\wx{R}$, it suffices to determine the Cartier $R$-submodules of $\wx{S}$ and $K$.
	
	\begin{lemma}
		\label{lem:nows}
		$\wx{S}$, viewed as an $R$-module, admits no nontrivial Cartier $R$-submodules.
	\end{lemma}

	\begin{proof}
		Since $S$ is regular, it is in particular $F$-rational; i.e., the test module $\tau (\wx{S})$ equals $\wx{S}$. By \cite[Theorem 5.1]{CRS23} (cf. \cite[Theorem 6.26]{ST14} or \cite[Chapter 5, Corollary 7.19]{SS26}) and Equation \ref{eq:canmoduleexactseq}, the Grothendieck dual $\wx{S} \to \wx{R}$ sends $\tau (\wx{S})$ bijectively onto $\tau (\wx{R})$. Hence, we can identify $\wx{S}$ with the test module $\tau (\wx{R})$. Finally, since $R$ is a domain, the smallest nonzero Cartier $R$-submodule of $\wx{R}$ must be $\tau (\wx{R}) = \wx{S}$.
	\end{proof}
	
	It now suffices to look at the Cartier $R$-submodules of $K$. To do so, first notice that $K = \coker (\wx{S} \to \wx{R})$, obtained by applying the Grothendieck duality functor $\hom _R (-, \wx{R})$ to the exact sequence
	\[ 0 \to R \to S \to S/R \to 0. \] 
	
	Thus, we see that $f$ annihilates $K$. This implies that any $R$-module structure of any $R$-submodule of $K$ is equivalent to a $R/fR \cong A$-submodule structure of $K$ as an $A$-module. Thus, it suffices to find the Cartier submodules of $K$ over $A$.
	
	Let $N$ be a nonzero Cartier $A$-submodule of $K$. Then since $K$ is an $A$-submodule of $\wx{B}$, $K$ is torsion-free. Hence, $N$ must have positive rank. By the commutative diagram in Proposition \ref{prop:evaldiagram}, 
	\begin{equation}
		\label{eq:kap}
		K = \{ \varphi \in \wx{B}: \varphi (1) = 0 \} \cong A^{\oplus p}, \hspace{10 pt} \varphi \mapsto (\varphi (Y), \varphi (Y^2), \dots, \varphi (Y^p)).
	\end{equation}
	
	Hence, the rank of $N$ must be between 1 and $p$, inclusive. We now proceed according to cases:
	
	\subsection{Non-Full-Rank Cartier Submodules of  $\wx{R}$}
	
	In this subsection, we will prove:
	
	\begin{prop}
		\label{prop:nonfullrank}
		$K$ has no nonzero Cartier $A$-submodule $N$ with $\rank N < p$.
	\end{prop}
	
	To prove this, we first set up some notation. Let $M$ be the splitting field of $f$ over the fraction field $K (A)$ of $A$. In particular, $M \neq K (B)$ is Galois over $K (A)$ and $G := \text{Gal} (M/K (A)) = \pgl _2 (\Fp)$ (cf. Proposition \ref{prop:galoisgroup}) acts transitively on the set of roots of $f$ in $M$. Base change $K$ and $N$ to $M$ over $A$. Then the induced map $T^e_B \otimes \id_M$ satisfies
	\[ (T^e_B \otimes \id_M) ((F^e_* K) \otimes _A M) = K \otimes _A M, \hspace{10 pt} (T^e_B \otimes \id_M) ((F^e_* N) \otimes _A M) \subseteq N \otimes _A M. \]
	
	There is also a natural action of $G$ on $\wx{B} \otimes _A M$ (and hence also on $K \otimes _A M$) given by 
	\begin{equation}
		\label{eq:galoisaction}
		\sigma \cdot (a \otimes m) = a \otimes \sigma (m)
	\end{equation}
	
	on pure tensors, and extended $A$-(and also $K (A)$-)linearly. This action is in general only $M$-semilinear on the right, and both $K \otimes _A M$ and $N \otimes _A M$ are invariant under this action.
	
	We will turn these base changed modules into more accessible forms. Since $[K(B): K(A)] = p + 1$, there exist $p + 1$ embeddings $\dott{\sigma}{p + 1}$ of $K (B)$ into an algebraic closure $\overline{K (A)}$ that fix $K (A)$ elementwise. In fact, by definition of $M$, we can view these maps as embeddings $\sigma_i: K (B) \hookrightarrow M$. Moreover, $G$ acts as permutations on the set $\{ \dott{\sigma}{p + 1} \}$ by composition on the left.
	
	\begin{lemma}
		\label{lem:kotimesm}
		We have a natural isomorphism of $M$-vector spaces
		\begin{equation}
			\label{eq:zerosum}
			K \otimes _A M \cong \left\{ (a_{\sigma_1} , \dots , a_{\sigma_{p + 1}}) \in M^{\oplus (p + 1)} : \sum _{i = 1}^{p + 1} a_{\sigma_i} = 0 \right\} =: V.
		\end{equation}
		
		In other words, $K \otimes _A M$ can be identified with the $T_{K (B)/K(A)}$-zero subspace of $M^{\oplus (p + 1)}$. Under this identification, the Galois action in Equation \ref{eq:galoisaction} becomes
		\begin{equation}
			\label{eq:newgaloisaction}
			\sigma \cdot (a_{\sigma_1}, \dots, a_{\sigma_{p+ 1}}) = (\sigma (a_{\sigma^{-1} \circ \sigma_1}), \dots , \sigma (a_{\sigma^{-1} \circ \sigma_{p + 1}})).
		\end{equation}
	\end{lemma}
	
	\begin{remark}
		Note that the Galois action in Lemma \ref{lem:kotimesm} leaves $K \otimes _A M$ invariant, as given $(a_{\sigma_1}, \dots , a_{\sigma_{p +1}}) \in K \otimes _A M$, we have 
		\[ \sum _{i = 1}^{p + 1} \sigma (a_{\sigma^{-1} \circ \sigma_i}) = \sigma \left( \sum _{i = 1}^{p + 1}  a_{\sigma^{-1} \circ \sigma_i} \right) = \sigma (0) = 0. \]
		
		Similarly, the action leaves $N \otimes _A M$ invariant.
	\end{remark}
	
	\begin{proof}[Proof of Lemma \ref{lem:kotimesm}]
		There is a natural $M$-vector space isomorphism
		\[ K (B) \otimes _{K (A)} M \to M^{\oplus (p + 1)}, \hspace{10 pt} a \otimes m \mapsto (\sigma_1 (a) m, \dots , \sigma_{p + 1} (a) m). \]
		
		Under this isomorphism, the induced map $T_{K (B)/K(A)} \otimes \id_M$ can be identified with the $M$-linear trace $T_{M^{\oplus (p + 1)}/M}$. Indeed, for any $a \otimes m \in K (B) \otimes _{K (A)} M$, we have
		\[ (T_{K (B)/K(A)} \otimes \id_M) (a \otimes m) = \left( \sum _{i = 1}^{p + 1} \sigma_i (a) \right) m = T_{M^{\oplus (p + 1)}/M} (\sigma_1 (a)m , \dots , \sigma _{p + 1} (a) m). \]
		
		By Remark \ref{rem:fieldtrace}, the trace map $T_{B/A}: \wx{B} \to \wx{A}$ is the restriction of $T_{K (B)/ K (A)}$ to $\wx{B}$. Hence, as $K \otimes _A M = K \otimes _{K (A)} M$, we have
		\[ K \otimes _A M = \ker (T_{K (B)/K(A)} \otimes \id_M) \cong \ker (T_{M^{\oplus (p + 1)}/M}) = \left\{ (a_{\sigma_1} , \dots , a_{\sigma_{p + 1}}) \in M^{\oplus (p + 1)} : \sum _{i = 1}^{p + 1} a_{\sigma_i} = 0 \right\}. \]
		
		We now show the identification of Galois actions. Indeed, let $v = \sum _j a_j \otimes m_j \in K \otimes _A M$. We identify $v$ via Equation \ref{eq:zerosum} to
		\[ v = \left( \sum_j \sigma_1 (a_j) m_j, \dots , \sum _j \sigma_{p + 1} (a_j) m_j \right) =: (b_{\sigma_1}, \dots , b_{\sigma_{p + 1}}). \]
		
		The action in Equation \ref{eq:galoisaction} gives
		\[ \begin{aligned}
			\sigma \cdot v &= \sum_j a_j \otimes \sigma(m_j) \\
			&= \left( \sum_j \sigma_1 (a_j) \sigma(m_j), \dots , \sum_j \sigma_{p + 1} (a_j) \sigma (m_j) \right) \\
			&= \left( \sum_j (\sigma \circ \sigma^{-1} \circ \sigma_1) (a_j) \sigma(m_j), \dots , \sum_j (\sigma \circ \sigma^{-1} \circ \sigma_{p + 1}) (a_j) \sigma (m_j) \right) \\
			&= \left( \sigma \left( \sum_j (\sigma ^{-1} \circ \sigma_1) (a_j) m_j \right), \dots , \sigma \left( \sum_j (\sigma^{-1} \circ \sigma_{p + 1}) (a_j) m_j \right) \right) \\
			&= (\sigma (b_{\sigma^{-1} \circ \sigma_1}), \dots , \sigma(b_{\sigma^{-1} \circ \sigma_{p +1}})).
		\end{aligned} \]
	\end{proof}
	
	We will now express $T_B \otimes \id_M$ in terms of the $T_{M/K(A)}$-transpose (cf. Remark \ref{rem:fieldtrace}) $T_M$ of $T_{K(A)}$. First, note that $M$ is finite separable over $K(A)$ by Lemma \ref{lem:irred}. Thus, the relative Frobenius $F_{M/K(A)}: (F_* K (A)) \otimes _{K(A)} M \to F_* M$ sending $(F_* a) \otimes m \mapsto F_* (m^p a)$ is an isomorphism (cf. \cite[\href{https://stacks.math.columbia.edu/tag/0EBS}{Tag 0EBS}]{stacks-project} or \cite[Chapter 1, Proposition 5.10]{SS26}). The Frobenius trace $T_M$ is thus given by $F_* (m^p a) \mapsto m T_{K (A)} (F_* a)$ for any $m \in M$ and $a \in K (A)$. We also induce isomorphisms
	\[ (F_* K) \otimes _A M \to F_* (K \otimes _A M), \hspace{10 pt} (F_* a) \otimes m \mapsto F_* (a \otimes m^p). \]
	
	and similarly for $(F_* N) \otimes _A M \cong F_* (N \otimes _A M)$. Under this isomorphism, the induced Frobenius trace $T_B \otimes \id_M$ becomes an $M$-linear map
	\[ T': F_* (K \otimes _A M) \to K \otimes _A M, \hspace{10 pt} F_* (a \otimes m^p) \mapsto T_B (F_* a) \otimes m. \]
	
	\begin{lemma}
		\label{lem:newtrace}
		Let $V$ be as in Lemma \ref{lem:kotimesm}. The $M$-linear map $T'': F_* V \to V$ sending $(F_* a_{\sigma_1}, \dots , F_* a_{\sigma_{p + 1}}) \mapsto (T_M (F_* a_{\sigma_1}), \dots , T_M (F_* a_{\sigma_{p + 1}}))$ makes the following diagram commute.
		\begin{equation}
			\label{eq:t't''}
			\begin{tikzcd}
				F_* (K \otimes _A M) \ar[r, "T'"] \ar[d, "\sim"] & K \otimes _A M \ar[d, "\sim"] \\
				F_* V \ar[r, "T''"] & V.
			\end{tikzcd}
		\end{equation}
	\end{lemma}
	
	\begin{remark}
		\label{rem:commuteswithgalois}
		It is easily checked that $T_M$ is compatible with the Galois action on $K \otimes _A M$ given in Equation \ref{eq:newgaloisaction}, in the sense that for any $\sigma \in G$ and $(a_{\sigma_1}, \dots , a_{\sigma_{p + 1}})$, we have 
		\[ \sigma \cdot (T_M (F_* a_{\sigma_1}), \dots , T_M (F_* a_{\sigma_{p + 1}})) = T'' (F_* (\sigma \cdot (a_{\sigma_1}, \dots , a_{\sigma_{p +1}}))). \]
	\end{remark}
	
	\begin{proof}[Proof of Lemma \ref{lem:newtrace}]
		All maps here are $M$-linear, so it suffices to check this on pure tensors. Let $F_* (a \otimes m^p) \in F_* (K \otimes _A M)$. Then going right and down the diagram in Equation \ref{eq:t't''} gives
		\[ F_* (a \otimes m^p) \mapsto T_B (F_* a) \otimes m \mapsto \left( \sigma _1 (T_B (F_* a)) m, \dots , \sigma_{p + 1} (T_B (F_* a)) m \right). \]
		
		On the other hand, going down and right the diagram gives
		\[ F_* (a \otimes m^p) \mapsto (F_* (\sigma_1 (a) m^p), \dots , F_* (\sigma_{p + 1} (a) m^p)) \mapsto (m T_M (F_* \sigma_1 (a)), \dots , m T_M (F_* \sigma_{p + 1} (a))). \]
		
		It is easily checked that $\sigma_i \circ T_B = T_M \circ F_* \sigma_i$ for all $i$. Hence, we are done.
	\end{proof}
	
	We can now characterize the structure of $N \otimes _A M$. We first show that being a Cartier submodule restricts the structure of $N \otimes _A M$, then we show that the induced Galois action given in Lemma \ref{lem:kotimesm} rules out all such cases.
	
	\begin{prop}
		\label{prop:onlyinfp}
		Suppose $\rank N = n$, so that $N \otimes _A M \cong M^{\oplus n}$. Let $N_0 := (N \otimes _A M) \cap \Fp[p]^{\oplus (p + 1)}$. Then the identification of $K \otimes _A M$ in Lemma \ref{lem:kotimesm} identifies $N \otimes _A M \cong N_0 \otimes _{\Fp} M$, and $\dim _{\Fp} N_0 = n$.
	\end{prop}
	
	\vspace{-15pt}
	\begin{proof}
		Choose a basis $\{ \dott{v}{n} \}$ for $N \otimes _A M$ over $M$ such that the images of $\{ \dott{v}{n} \}$ under the isomorphism in Lemma \ref{lem:kotimesm} are in reduced row echelon form. It suffices to show that the $v_i$ all live in $\Fp^{\oplus (p + 1)}$. By abuse of notation, write each $v_i = (a_{i, \sigma_1}, \dots , a_{i, \sigma_{p + 1}}) \in V$, and without loss of generality the $v_i$ are arranged in order of pivot position. Since $N$ is a Cartier $A$-submodule of $K$, by Lemma \ref{lem:newtrace}, $T'' (F_* (N \otimes _A M)) \subseteq N \otimes _A M$. More explicitly, if $\dott{b}{n} \in M$, then there exist $\dott{c}{n} \in M$ such that 
		\begin{equation}
			\label{eq:t''}
			T'' \left( F_* \sum _{i = 1}^n b_i v_i \right) = \sum _{i = 1}^n c_i v_i.
		\end{equation}
		
		For each $i$, let $j_i$ be the pivot position of $v_i$; i.e., $a_{i, \sigma_{j_i}} = 1$ and $a_{i, \sigma_{\ell}} = 0$ for all $\ell < j_i$. Then using Lemma \ref{lem:newtrace} gives us that 
		\[ T_M (F_* b_i) = T_M (F_* b_i a_{i, \sigma_{j_i}}) = c_i a_{i, \sigma_{j_i}} = c_i \]
		
		for all $i \in \{ 1, \dots , n \}$. Hence, Equation \ref{eq:t''} becomes
		\[ T'' \left( F_* \sum _{i = 1}^n b_i v_i \right) = \sum _{i = 1}^n c_i v_i = \sum _{i = 1}^n T_M (F_* b_i) v_i \]
		
		for all $\dott{b}{n} \in M$. In particular, $T'' (F_* b_i v_i) = T'' (F_* b_i) v_i$ for all $i$, or equivalently $T_M (F_* b_i a_{i, \sigma_j}) = T_M (F_* b_i) a_{i, \sigma_j}$ for all $i, j$, and all $b_i \in M$. Fix $i$, and for each $j$, replace $b_i$ with $b_i a_{i, \sigma_j}$. Then by $p^{-1}$-linearity of $T_M$, we have
		\[ T_M (F_* b_i) a_{i, \sigma_j} = T_M (F_* b_i a_{i, \sigma_j}^p) = T_M (F_* (b_i a_{i, \sigma_j}^{p - 1}) a_{i, \sigma_j}) = T_M (F_* b_i a_{i, \sigma_j}^{p - 1}) a_{i, \sigma_j}  = \dots = T_M (F_* b_i) a_{i, \sigma_j}^p \]
		
		for all $j$ and all $b_i \in M$. This implies $a_{i, \sigma_j} = a_{i, \sigma_j}^p$ for all $i, j$, and so $a_{i, \sigma_j} \in \Fp$ for all $i, j$.
	\end{proof}
	
	\begin{proof}[Proof of Proposition \ref{prop:nonfullrank}]
		Suppose $N$ is a nonzero Cartier $A$-submodule of $K$ with $\rank N = n < p$. By Proposition \ref{prop:onlyinfp}, we $N \otimes _A M \cong N_0 \otimes _{\Fp} M$, with $M$-linear action of $G$ given by Equation \ref{eq:newgaloisaction}. Thus, $G$ acts as permutations on the components of each element of $N_0$. Also, $N_0$ is a $G$-invariant subspace of $V \cap \Fp^{\oplus (p + 1)} =: V'$.
		
		To show that no such $N$ exists, it suffices to show that the only $G$-invariant subspaces of $V'$ are 0 and itself. Indeed, clearly both $0$ and $V'$ are $G$-invariant. Suppose $U$ is a nonzero $G$-invariant subspace of $V'$. Let $\sigma \in G$ be the element that fixes $\sigma_1$ and such that $\sigma^{-1} \circ \sigma_i = \sigma_{i + 1}$ for $i > 1$ (such an element exists because the set $\{ \dott{\sigma}{p + 1} \}$ is in bijection with $\PP{1}{\Fp}$ and $G$ is identified with $\pgl_2 (\Fp)$). Clearly, the fixed subspace $(V')^{\langle \sigma \rangle}$ of $V'$ under the subgroup generated by $\sigma$ is $\Fp[p] (0, 1, \dots, 1)$; i.e., $(V')^{\langle \sigma \rangle}$ is 1-dimensional. On the other hand $\sigma^p$ is the trivial permutation $\id$; i.e., $(\sigma - \id)^p = \sigma^p - \id = 0$. Since $U$ is a nonzero $\langle \sigma \rangle$-invariant subspace, the fixed subspace $U^{\langle \sigma \rangle} = \ker(\sigma - \id) \cap U$ is a nonzero subspace of $(V')^{\langle \sigma \rangle}$. Thus, $U^{\langle \sigma \rangle} = (V')^{\langle \sigma \rangle}$. 
		
		By transitivity of $G$ and $G$-invariance of $U$, $U$ must contain all elements in the orbit of $(0, 1, \dots, 1)$; i.e.,
		\[ \left\{ (1, \dots, 1, \underbrace{0}_{j\text{th position}}, 1, \dots, 1) : j = 1, \dots, p + 1 \right\} \subseteq U. \]
		
		However, the former set forms a basis for $V'$ over $\Fp$. This shows that $U = V'$. 
	\end{proof}
	
	\begin{remark}
		\label{rem:reptheory}
		The proof of Proposition \ref{prop:nonfullrank} can be repackaged in terms of representation theory language. The vector space $V$ in Lemma \ref{lem:newtrace} is the Steinberg representation of $G$, and is absolutely irreducible. See for example \cite[Section 3.7]{Hum05} for more details on the Steinberg representation.
	\end{remark}
	
	\begin{remark}
		We did not need that $G = \pgl_2 (\Fp)$ to prove Proposition \ref{prop:nonfullrank}. All we needed was that $G$ acts transitively as permutations on the set $\{ 1, \dots, p + 1 \}$ and that $G$ contains an element of order $p$ (which must necessarily be a $p$-cycle as $G$ is a subgroup of $S_{p + 1}$).
	\end{remark}
	
	\subsection{Full-Rank Cartier Submodules of  $\wx{R}$}
	We now turn to the case $\rank N = \rank K$.
	
	\begin{prop}
		\label{prop:fullrank}
		If $N$ is a Cartier $A$-submodule of $K$ with $\rank N = \rank K$, then $N = K$.
	\end{prop}
	
	The proof strategy in Proposition \ref{prop:nonfullrank} does not work here because $N \otimes _A M = K \otimes _A M$ in this case. Instead, we will first prove the following.
	
	\begin{prop}
		\label{prop:tp-1surj}
		The Frobenius trace $T_B^e$ satisfies $T_B^e (F_* t^{p^e - 1} K) = K$. More explicitly, under the identification given in Equation \ref{eq:kap}, if $(\dott{a}{p}) \in K$, then there exists $(\dott{b}{p}) \in t^{p^e - 1} K$ such that $T^e_B (\dott{F_* b}{p}) = (\dott{a}{p})$.
	\end{prop}
	
	\begin{remark}
		\label{rem:rfinjective}
		Proposition \ref{prop:tp-1surj} implies that $R$ is $F$-injective. Indeed, it implies that $T_B (F_* K) = K$. Then we obtain that $T_R: F_* R \to R$ is surjective by applying the Snake Lemma to the exact sequence 
		\[ \begin{tikzcd}
			0 \ar[r] & F_* \wx{S} \ar[d, "T_S"] \ar[r] & F_* \wx{R} \ar[d, "T_R"] \ar[r] & F_* K \ar[d, "T_B"] \ar[r] & 0 \\
			0 \ar[r] & \wx{S} \ar[r] & \wx{R} \ar[r] & K \ar[r] & 0
		\end{tikzcd} \]
		
		obtained from Equation \ref{eq:canmoduleexactseq}. Finally, we are done by Remark \ref{rem:dualfinjective}.
	\end{remark}
	
	To prove Proposition \ref{prop:tp-1surj}, we first explicitly write down the action of $T_B$ on $K$. By Lemma \ref{lemma:basicfacts} (1), for each nonnegative integer $m$, we may write
	\[ Y^m = \sum _{j = 0}^p c_{m, j} Y^j \]
	
	for some uniquely determined $c_{m, j} \in A$. Now, fix $\varphi \in K$ with $\varphi (Y^j) =: b_j$ for each $1 \le j \le p$. By Equation \ref{eq:kap}, we identify $\varphi = (\dott{b}{p})$. For each nonnegative integer $m$, $e$, we have
	\begin{equation}
		\label{eq:TBmatrix}
		\begin{aligned}
			T^e_B (\dott{F^e_*b}{p}) &= (T^e_A (F^e_* (\varphi (Y^{mp^e}))))_{m = 1}^p \\
			&= \left( T^e_A \left( F^e_* \sum_{j = 0}^p \varphi (c_{mp, j} Y^j) \right) \right)_{m = 1}^p \\
			&= \left( T^e_A \left( F^e_* \sum_{j = 1}^p c_{mp^e, j} b_j \right) \right)_{m = 1}^p \\
			&= (T^e_A)^{\oplus p} (F^e_* C_e \begin{bmatrix}
				b_1 & \dots & b_p
			\end{bmatrix}^T),
		\end{aligned}
	\end{equation} 
	
	where $C_e = [c_{mp^e, j}]_{m, j = 1}^p$. We now prove a lemma that will be useful in the proof of Proposition \ref{prop:fullrank} later.
	
	\begin{lemma}
		\label{lemma:etalerelfrobiso}
		For any prime ideal $\qu$ not containing $t$ and any $e$, the matrix $C_e$ is invertible over $A_{\qu}$.
	\end{lemma}
	
	\vspace{-15pt}
	\begin{proof}
		By Lemma \ref{lem:etaleafterinvertingt}, $B_{\qu}$ is etale finite over $A_{\qu}$. Thus, the relative Frobenius 
		\[ F^e_{B_{\qu}/ A_{\qu}}: (F^e_* A_{\qu}) \otimes _{A_{\qu}} B_{\qu} \to F^e_* B_{\qu} \]
		
		is an $F^e_* A_{\qu}$-linear isomorphism. Pick ordered $F^e_* A_{\qu}$ bases $\{ (F^e_* 1) \otimes Y^m : m = 0, 1, \dots , p \}$ and $\{ F^e_* Y^m: m = 0, 1, \dots , p \}$ of $(F^e_* A_{\qu}) \otimes _{A_{\qu}} B_{\qu}$ and $F^e_* B_{\qu}$ respectively. Then the relative Frobenius $F^e_{B_{\qu}/ A_{\qu}}$ sends the basis element $(F^e_* 1) \otimes Y^m$ to 
		\[ F^e_* Y^{mp^e} = F^e_* \left( \sum _{j = 0}^p c_{mp^e, j} Y^j \right). \]
		
		This implies that the matrix representation of $F^e_{B_{\qu}/ A_{\qu}}$ with respect to these ordered bases is 
		\[ \begin{bmatrix}
			1 & * \\
			0 & C_e^T
		\end{bmatrix}. \]
		
		Since $F^e_{B_{\qu}/ A_{\qu}}$ is an isomorphism, this matrix is invertible. Therefore, $C_e$ is also invertible over $A_{\qu}$.
	\end{proof}
	
	We digress to explicitly find a closed form for the coefficients $c_{m, j}$. By the definition of $f$, we have 
	\[ Y^{p + 1} = t^{p - 1} Y^p + xY - t^{p - 1} (x + t). \]
	
	This implies that for each $m \ge p + 1$, we have
	\[  Y^m = t^{p - 1} Y^{m - 1} + xY^{m - p} - t^{p - 1} (x + t) Y^{m - p - 1}. \]
	
	Thus, for each $0 \le j \le p$, the $c_{m, j}$ satisfy the recurrence relation
	\[ c_{m, j} = t^{p - 1} c_{m - 1, j} + x c_{m - p, j} - t^{p - 1} (x + t) c_{m - p - 1, j}, \]
	
	with initial conditions $c_{m, j} = \delta_{mj}$ for $0 \le m \le p$.
	 
	\begin{lemma}
		For each nonnegative integer $N$ and each $0 \le j \le p$, define
		\[ H_N = \sum _{\substack{i, \ell, r \ge 0 \\ p(\ell + r) + i + r = N}} \binom{i + r}{r} \binom{\ell + r}{r} (-1)^r t^{(p - 1)i + pr} x^{\ell}. \]
		
		For $N < 0$, set $H_N = 0$. Then the coefficients satisfy
		\[ \begin{cases}
			c_{m, 0} = H_m - t^{p - 1} H_{m - 1} - x H_{m - p}  & \\
			c_{m, j} = H_{m - j} - t^{p - 1} H_{m - j - 1} & 1 \le j < p \\
			c_{m, p} = H_{m - p}.
		\end{cases} \]
	\end{lemma}
	
	\begin{proof}
		For each $0 \le j \le p$, let
		\[ G_j (s) := \sum _{m = 0}^{\infty} c_{m, j} s^m \]
		
		be the generating function whose coefficients are the $c_{m, j}$. The recurrence relation implies that
		\[ \sum _{m = p + 1} ^{\infty} c_{m, j} s^m = \sum _{m = p + 1}^{\infty} (t^{p - 1} c_{m - 1, j} + x c_{m - p, j} - t^{p - 1} (x + t) c_{m - p - 1, j}) s^m. \]
		
		Rewriting this equation in terms of $G_j (s)$ gives us 
		\[ G_j (s) - s^j = s t^{p - 1} G_j (s) - \sum_{m = 0}^{p - 1} t^{p - 1} c_{m, j} s^{m + 1} + xs^p G_j (s) - c_{0, j} xs^p - t^{p - 1} (x + t) s^{p + 1} G_j (s).  \]
		
		Let $D (s) : = 1 - t^{p - 1} s - xs^p + t^{p - 1} (x + t) s^{p + 1} = (1 - t^{p - 1} s)(1 - xs^p) + t^p s^{p + 1}$. Then we obtain
		\[ G_j (s) = \frac{1}{D (s)} \left( s^j - \sum _{m = 0}^{p - 1} t^{p - 1} c_{m, j} s^{m + 1} - x c_{0, j} s^p \right). \]
		
		Using the initial conditions $c_{m, j} = \delta_{mj}$ for $0 \le m \le p$ now gives us
		\begin{equation}
			\label{eq:genfun}
			\begin{cases}
				G_0 (s) = \dfrac{1 - t^{p - 1} s - xs^p}{D (s)} & \\
				G_j (s) = \dfrac{s^j (1 - t^{p - 1} s)}{D (s)} & 1 \le j < p \\
				G_p (s) = \dfrac{s^p}{D (s)}.
			\end{cases}
		\end{equation}
		
		Next, we will express the fraction $D(s)^{-1}$ as a power series. We have 
		\[ \begin{aligned}
			\frac{1}{D (s)} &= \left( \frac{1}{(1 - t^{p - 1} s)(1 - xs^p)} \right) \left( \frac{1}{1 + \dfrac{t^p s^{p + 1}}{(1 - t^{p - 1} s)(1 - xs^p)}} \right) \\
			&= \sum _{r = 0}^{\infty} \frac{(-t^p)^r s^{r(p + 1)}}{(1 - t^{p - 1} s)^{r + 1} (1 - xs^p)^{r + 1}}.
		\end{aligned} \] 
		
		Using the extended binomial formula gives us
		\[ (1 - t^{p - 1} s)^{-r - 1} = \sum _{i = 0}^{\infty} \binom{ -r - 1}{i} (-1)^i t^{(p - 1) i} s^i = \sum _{i = 0}^{\infty} \binom{i + r}{r} t^{(p - 1) i} s^i, \hspace{10 pt} (1 - xs^p)^{-r - 1} = \sum _{\ell = 0}^{\infty} \binom{\ell + r}{r} x^{\ell} s^{p \ell}. \]
		
		Putting this into out power series expression for $D(s)^{-1}$ gives
		\[ \frac{1}{D (s)} = \sum _{r = 0}^{\infty} \sum _{i, \ell \ge 0}^{\infty} \binom{i + r}{r} \binom{\ell + r}{r} (-1)^r t ^{(p - 1)i + pr} x^{\ell} s^{p (\ell + r) + i + r} = \sum _{N = 0}^{\infty} H_N s^N. \]
		
		All the formulas for the $c_{m, j}$ now follow easily from Equation \ref{eq:genfun}.
	\end{proof}
	
	\begin{remark}
		\label{rem:hnrecurrence}
		We will not need most of the formulations of the $H_N$ in this paper. However, if $N = mp$ for $m \le p - 1$, then $H_N$ takes on a simpler form:
		\[ H_{mp} = \sum _{\substack{i, \ell \ge 0 \\ i = p (m - \ell)}} t^{(p - 1) i} x^{\ell} = \sum _{\ell = 0}^{m} t^{(p - 1)p(m - \ell)} x^{\ell}. \]
	\end{remark}
	
	\begin{proof}[Proof of Proposition \ref{prop:tp-1surj}]
		We only prove this for $e = 1$; the other cases follow from Remark \ref{rem:tracegenerates}. Fix $(\dott{a}{p}) \in K$. We claim that $T_B (F_* 0, \dots, F_* 0, F_* b_p) = (\dott{a}{p})$, where
		\begin{equation}
			\label{eq:finalbp}
			b_p = a_1^p t^{p - 1} x^{p - 1} + \sum _{j = 2} ^p (a_j - t^{p - 1} a_{j - 1})^p t^{p - 1} x^{p - j}.
		\end{equation}
		
		In particular, we see that $b_p \in t^{p - 1} \wx{A}$, so this proves our proposition. 
		
		We find $(\dott{b}{p}) \in t^{p - 1} K$ such that $T_B (\dott{F_*b}{p}) = (\dott{a}{p})$. By our explicit characterization of $T_B$, reading off the first component gives us $T_A (F_* b_p) = a_1$. By surjectivity of $T_A$, we can choose $b_p = a_1^p t^{p - 1} x^{p - 1} + g_1$, where $T_A (F_* g_1) = 0$. Now, we put $b_1 = \dots = b_{p - 1} = 0$. This simplifies the computations: for $m \in \{ 2, \dots , p \}$, the $m$th component of $T_B (\dott{F_* b}{p}) = (\dott{a}{p})$ becomes
		\begin{equation}
			\label{eq:hm-1}
			T_A (F_* H_{(m - 1) p} b_p) = a_m.
		\end{equation}
		
		We will prove by induction on $m$ that we can write 
		\begin{equation}
			\label{eq:updatebp}
			b_p = a_1^p t^{p - 1} x^{p - 1} + \sum _{j = 2}^m (a_j - t^{p - 1} a_{j - 1})^p t^{p - 1} x^{p - j} + g_m,
		\end{equation}
		
		where $T_A (F_* g_m) = \dots = T_A (F_* x^{m - 1} g_m) = 0$. Notice that $T_A (F_* b_p) = a_1$, and for $j > 1$, we have $T_A (F_* x^{j - 1} b_p) = a_j - t^{p - 1} a_{j - 1}$.
		
		Base case: $m = 2$
		
		By Remark \ref{rem:hnrecurrence}, we have $H_p = t^{p (p -1)} + x$. Thus, Equation \ref{eq:hm-1} becomes
		\[ a_2 = T_A (F_* t^{p (p - 1)} b_p) + T_A (F_* x b_p) = t^{p - 1} T_A (F_* b_p) + T_A (F_* x b_p) = t^{p - 1} a_1 + T_A F_* (x b_p). \]
		
		Thus, we want $b_p$ to satisfy both $T_A (F_* b_p) = a_1$ and $T_A (F_* x b_p) = a_2 - t^{p - 1} a_1$. This gives us 
		\[ b_p = a_1^p t^{ p - 1} x^{p - 1} + (a_2 - t^{p - 1} a_1)^p t^{p - 1} x^{p - 2} + g_2, \]
		
		where $T_A (F_* g_2) = T_A (F_* x g_2) = 0$.
		
		Inductive step: Assume that for some $m \in \{ 2, \dots , p \}$, we have obtained $b_p$ as in Equation \ref{eq:updatebp}. We shall show that we can ``update" $b_p$ for the $m + 1$ position.
		
		By Remark \ref{rem:hnrecurrence}, Equation \ref{eq:hm-1} becomes
		\[ \begin{aligned}
			a_{m + 1} &= T_A (F_* H_{mp} b_p) = \sum _{\ell = 0}^m t^{(p - 1) (m - \ell)} T_A (F_*  x^{\ell} b_p) \\
			&= T_A (F_* x^m b_p) + \left( \sum _{\ell = 1}^{m - 1} t^{(p - 1)(m - \ell)} T_A (F_* x^{\ell} b_p) \right) + t^{(p - 1) m} a_1 \\
			&= T_A (F_* x^m b_p) + \left( \sum _{\ell = 1}^{m - 1} t^{(p - 1)(m - \ell)} (a_{\ell + 1} - t^{p - 1} a_{\ell}) \right) + t^{(p - 1) m} a_1 \\
			&= T_A (F_* x^m b_p) + t^{p - 1} a_m.
		\end{aligned} \]
		
		By the same argument as in the base case, we will have produced $b_p$ in the form of Equation \ref{eq:updatebp}. This proves the inductive step.
		
		Finally, we choose $g_p = 0$, and we are done.
	\end{proof}
	
	With the surjectivity of $T_B^e$ on $F_* t^{p^e - 1} K$, we can now prove our main result in this subsection.
	
	\begin{proof}[Proof of Proposition \ref{prop:fullrank}]
		Let $N$ be a Cartier $A$-submodule of $K$ with $\rank N = \rank K$. Then since both $N$ and $K$ are finitely-generated $A$-modules of finite rank, there exists $s \in A$ such that $sK \subseteq N$. Let $\qu$ be a prime ideal of $A$ with $t \notin \qu$. Then $N_{\qu}$ is a Cartier $A_{\qu}$-submodule of $K_{\qu}$ with $sK_{\qu} \subseteq N_{\qu}$. By Krull Intersection Theorem, there exists $e > 0$ such that $c \notin \mpe$. Therefore, by Lemma \ref{lemma:etalerelfrobiso} and Equation \ref{eq:TBmatrix},
		\[ (T^e_B)_{\qu} (F^e_* s K_{\qu}) = (T^e_A)^{\oplus p} _{\qu} (F^e_* C_e s A_{\qu}^{\oplus p}) = (T^e_A)^{\oplus p} (F^e_* s A_{\qu}^{\oplus p}) = A_{\qu}^{\oplus p} = K_{\qu}. \]
		
		The last equality comes from the fact that $A_{\qu}$ is regular and hence strongly $F$-regular. Since $N_{\qu}$ is a Cartier submodule of $K_{\qu}$, we obtain
		\[ K_{\qu} = (T^e_B)_{\qu} (F^e_* s K_{\qu}) \subseteq (T^e_B)_{\qu} (F^e_* N_{\qu}) \subseteq N_{\qu}. \]
		
		Hence, $K_{\qu} = N_{\qu}$. Therefore, $\supp _A (K/N) \subseteq V (t)$, or that $t^{\ell} K \subseteq N$ for some positive integer $\ell$. Without loss of generality, assume $\ell = p^e - 1$ for some positive integer $e$. Applying $T_B^e$ to both sides and using Proposition \ref{prop:tp-1surj} shows $K = N$.
	\end{proof}
	
	Now that we have characterized all the Cartier $A$-submodules of $K$, we are ready to prove Proposition \ref{thm:cartierantinilpotence}.
	
	\begin{proof}[Proof of Proposition \ref{thm:cartierantinilpotence}]
		Let $N$ be a nonzero Cartier $R$-submodule of $\wx{R}$. By Equation \ref{eq:canmoduleexactseq} and Lemma \ref{lem:nows}, $N$ must contain $\wx{S}$, and $N/ \wx{S}$ is a Cartier $A$-submodule of $K = \wx{R}/ \wx{S}$. However, by Propositions \ref{prop:nonfullrank} and \ref{prop:fullrank}, $N/ \wx{S}$ must be either 0 or $K$. Thus, $N$ is either $\wx{S}$ or $\wx{R}$. Either case is good by Proposition \ref{prop:fpureantinil} and Remark \ref{rem:rfinjective}, so we are done.
	\end{proof}
	
	\section{Proofs of the Main Results}
	
	In this section, we finally prove Theorems \ref{thm:notlocalize} and \ref{thm:fannotcan}. We keep the setup of the previous sections. 
	
	\begin{proof}[Proof of Theorem \ref{thm:notlocalize}]
		We first treat the case $d = 3$. By Theorem \ref{thm:cartierantinilpotence}, $R$ is $F$-antinilpotent. We shall show that $R_{\pe}$ is not $F$-antinilpotent. By flatness of completion and \cite[\href{https://stacks.math.columbia.edu/tag/0ALZ}{Tag 0ALZ}]{stacks-project}), it suffices to show that $\xhat{R_{\pe}}$ is not $F$-antinilpotent. Let $B_2 = T_2 \times _{T_3} \xhat{A_{\pe}}$ be as in Remark \ref{rem:branch} and $\emm' = \pe \xhat{R_{\pe}}$ be as in Remark \ref{rem:expansionofprp}. We have a short exact sequence
		\[ 0 \to B_2 \to T_2 \oplus \xhat{A_{\pe}} \to T_3 \to 0. \]
		
		Taking the long exact sequence in local cohomology gives
		\begin{equation}
			\label{eq:lesofrphat}
			\begin{tikzcd}[sep = small]
				0 \ar[r] & H^1_{\emm'} (B_2) \ar[r] & \underbrace{H^1_{\emm'} (T_2)}_{= 0} \oplus H^1_{\emm'} (\xhat{A_{\pe}}) \ar[r] & H^1_{\emm'} (T_3) \ar[r] & H^2_{\emm'} (B_2) \ar[r] & \dots &
			\end{tikzcd} 
		\end{equation}
		
		The inclusion $\xhat{A_{\pe}} \hookrightarrow T_3$ splits, so the induced map $H^1_{\emm'} (\xhat{A_{\pe}}) \hookrightarrow H^1_{\emm'} (T_3)$ is also a split inclusion. Therefore, $H^1_{\emm'} (B_2)$ injects into $H^1_{\emm'} (T_2) = 0$, so $H^1_{\emm'} (B_2) = 0$. Hence, Equation \ref{eq:lesofrphat} induces an exact sequence
		\begin{equation}
			\label{eq:inclusionofh2mb2}
			0 \to H^1_{\emm'} (T_3) / H^1_{\emm'} (\xhat{A_{\pe}}) \to H^2_{\emm'} (B_2).
		\end{equation}
		
		Using the \v{C}ech complex (cf. \cite[\href{https://stacks.math.columbia.edu/tag/0A6R}{Tag 0A6R}]{stacks-project}) and Remark \ref{rem:expansionofprp}, we compute
		\[ H^1_{\emm'} (T_3) = H^1_{tT_3} (T_3) \cong \frac{T_3 [t^{-1}]}{T_3}, \hspace{10 pt} H^1_{\emm'} (\xhat{A_{\pe}}) = H^1_{t \xhat{A_{\pe}}} (\xhat{A_{\pe}}) \cong \frac{\xhat{A_{\pe}} [t^{-1}]}{\xhat{A_{\pe}}}. \]
		
		We now consider the element $\eta = [z/t] \in H^1_{\emm'} (T_3) / H^1_{\emm'} (\xhat{A_{\pe}}) \subseteq H^2_{\emm'} (B_2)$, where $z$ is as in Remark \ref{rem:rootzofg}. Note that $\eta$ is nonzero because $\{ 1, z , \dots, z^{p - 1} \}$ forms a basis for $T_3$ over $\xhat{A_{\pe}}$ and the degree of $\eta$ in $t^{-1}$ is positive. However,
		\begin{equation}
			\label{eq:etap}
			F(\eta) = \left[ \frac{z^p}{t^p} \right] = -\left[ \frac{ \beta_{p - 1} z^{p - 1}}{t^p} \right] - \left[ \frac{ \beta_{p - 2} z^{p - 2}}{t^p} \right] - \dots -\left[ \frac{ \beta_{1} z}{t^p} \right] - \left[ \frac{\beta_0}{t^p} \right].
		\end{equation}
		
		By Lemma \ref{lem:factorizationoff}, each $\beta_i$ is in $\xhat{A_{\pe}}$, and $\nu _t (\beta_{b_i}) = (p - 1) (p - 1 - i) + p \ge p$ for all $i > 0$, and $\beta_0/t^p \in \xhat{A_{\pe}} [t^{-1}]$. Hence, each term in Equation \ref{eq:etap} is either in $T_3$ or $\xhat{A_{\pe}} [t^{-1}]$, and so $F(\eta) = 0$. This shows that the Frobenius action on $H^2_{\emm'} (B_2)$ is not injective.
		
		To show that $\xhat{R_{\pe}}$ is not $F$-antinilpotent, it remains to show that the natural map $H^2_{\emm'} (\xhat{R_{\pe}}) \to H^2_{\emm'} (B_2)$ is surjective. Indeed, by Remark \ref{rem:branch}, the map $\xhat{R_{\pe}} \to B_2$ is surjective. Let $I := \ker (\xhat{R_{\pe}} \twoheadrightarrow B_2)$. Then by the long exact sequence in local cohomology, the cokernel of $H^2_{\emm'} (\xhat{R_{\pe}}) \to H^2_{\emm'} (B_2)$ is $H^3_{\emm'} (I)$. Now, $\dim I = \dim \supp _{\xhat{R_{\pe}}} I \le \dim \xhat{R_{\pe}} = 2$. Thus, $H^3_{\emm'} (I) = 0$. This finishes the proof for $d = 3$.
		
		If $d > 3$, then a similar proof holds by replacing $A$ with $A_{d} = k \llbracket x, t, \dott{u}{d - 3} \rrbracket$ and similarly for $B_d, S_d, R_d$, and replacing $\pe$ with $\pe_d = \pe R_d +  (\dott{u}{d - 3}) R_d$.
	\end{proof}
	
	\begin{proof}[Proof of Theorem \ref{thm:fannotcan}]
		Just as in the proof of Theorem \ref{thm:notlocalize}, it suffices to treat the case $d = 2$. In this case, we consider the ring $R' = R_{\pe}$. By the proof of Theorem \ref{thm:notlocalize}, $R_{\pe}$ is not $F$-antinilpotent. On the other hand, by Proposition \ref{prop:cartierlocal} and Theorem \ref{thm:cartierantinilpotence}, $R_{\pe}$ is Cartier antinilpotent.
	\end{proof}
	
	\begin{proof}[Proof of Theorem \ref{thm:compnotantinil}]
		Take $M = \wx{R_{\pe}}$. Then by Theorem \ref{thm:cartierantinilpotence}, $(\wx{R_{\pe}}, T_{R_{\pe}})$ is Cartier antinilpotent. However, by the proof of Theorem \ref{thm:notlocalize}, $\xhat{R_{\pe}}$ is not $F$-antinilpotent and hence also not Cartier antinilpotent by Remark \ref{rem:antinilpotenceremarks} (2). This shows that $\xhat{M}$ is also not Cartier antinilpotent.
	\end{proof}
	
	\bibliographystyle{amsalpha} 
	\bibliography{PaperList.bib}
	
\end{document}